\documentclass[11pt]{amsart}
\usepackage[margin=2.7cm]{geometry}
\usepackage{amssymb,mathtools,booktabs,enumitem,xcolor}
\usepackage[colorlinks,allcolors=blue!50!black]{hyperref}
\newif\ifworking \workingtrue
\newtheorem{theorem}{Theorem}[section]
\newtheorem{lemma}[theorem]{Lemma}
\newtheorem{proposition}[theorem]{Proposition}
\newtheorem{corollary}[theorem]{Corollary}
\newtheorem{maintheorem}{Theorem}

\theoremstyle{definition}

\newtheorem{example}[theorem]{Example}
\newtheorem{remark}[theorem]{Remark}
\newtheorem*{remark*}{Remark}
\numberwithin{equation}{section}

\expandafter\def\expandafter\UrlBreaks\expandafter{\UrlBreaks\do\_\do\,}
\newcommand{\leantag}[3]{\ifworking{\footnotesize\color{#1}\ [#2: \nolinkurl{#3}]}\else\ifhmode\unskip\fi\fi}
\newcommand{\lean}[1]{\leantag{green!35!black}{Lean}{#1}}

\newcommand{\notlean}[1]{\ifworking{\footnotesize\color{orange!75!black}\ [Not in Lean: #1]}\else\ifhmode\unskip\fi\fi}

\newcommand{\F}{\mathbb F_p}
\newcommand{\Z}{\mathbb Z}
\DeclareMathOperator{\Aut}{Aut}
\DeclareMathOperator{\Hol}{Hol}
\DeclareMathOperator{\GL}{GL}
\DeclareMathOperator{\Ann}{Ann}
\newcommand{\et}{\widetilde e}
\newcommand{\Cpp}{C_{p^2}\times C_p}

\title[Skew braces of order $p^3$]{Skew braces of order $p^3$:\\ a uniform classification, a duality, and a formal proof}
\author{Kayvan Nejabati Zenouz}

\begin{document}
\begin{abstract}
A skew brace is a set with two group operations that are linked by a weak distributive law. We classify the skew braces of order $p^3$, for a prime $p>3$,
and count the corresponding Hopf--Galois structures. The counts were first obtained in the author's thesis by a long case analysis. Here the proofs are short and
elementary: for each additive group the skew braces are given by a few explicit parameters in $\F$.

The tables of counts are symmetric when the two groups of the skew brace are exchanged, up to a simple factor for Hopf--Galois structures. The thesis asked why.
We answer this with a duality. A skew brace of order $p^3$ whose two groups are not isomorphic has a dual on the same set, with the same $\lambda$-map and with the two groups exchanged.
It is obtained by adding an alternating form to the addition, and exactly one form does this. We also show that the symmetry
already fails at order $p^4$.

The classification, the tables and the duality are formalised in the Lean theorem prover. The duality was found in the course of this formalisation.
\end{abstract}
\maketitle

\section{Introduction}

A \emph{skew brace} is a set $B$ with two group operations $+$ and $\circ$ such that
\begin{equation}\label{eq:brace}
a\circ(b+c)=a\circ b-a+a\circ c\qquad(a,b,c\in B).
\end{equation}
The group $(B,+)$ need not be abelian. Skew braces were introduced by Guarnieri and Vendramin \cite{GV17}, extending
Rump's braces \cite{Rum07a}, to study set-theoretic solutions of the Yang--Baxter equation. They also describe
Hopf--Galois structures on field extensions \cite{Bac16}. The simplest examples have $a\circ b=a+b$, or $a\circ b=b+a$.

Let $G$ and $N$ be finite groups of the same order. We write
\begin{itemize}
\item $\et(G,N)$ for the number of isomorphism classes of skew braces $B$ with $(B,\circ)\cong G$ and $(B,+)\cong N$;
\item $e(G,N)$ for the number of Hopf--Galois structures of type $N$ on a Galois extension of fields with group $G$.
\end{itemize}
For the second number the reader may take the formula in Theorem~\ref{thm:byott} as the definition; no field theory is used in this paper.
We study both numbers for groups of order $p^3$. This is the first order at which non-abelian $p$-groups appear. For odd $p$ there are five groups of this order: $C_{p^3}$, $\Cpp$, $C_p^3$,
the Heisenberg group $M_1$ of exponent $p$, and $M_2=C_{p^2}\rtimes C_p$ of exponent $p^2$.
Here $C_p^n$ always means the elementary abelian group $C_p\times\dots\times C_p$ with $n$ factors, that is, the additive group of the vector space $\F^n$. It should not be confused with the cyclic group $C_{p^n}$.

\begin{maintheorem}\label{thm:main}
Let $p>3$ be a prime, and let $G$ and $N$ be groups of order $p^3$. Then $\et(G,N)$ and $e(G,N)$ are given by
Table~\ref{tab:main}, and both are $0$ for every pair $(G,N)$ that is not in the table.
\lean{main_table}
\end{maintheorem}

\begin{table}[ht]
\centering
\begin{tabular}{lllll}
\toprule
$N=(B,+)$ & $G=(B,\circ)$ & $\et(G,N)$ & $e(G,N)$ & Proof\\
\midrule
$C_{p^3}$ & $C_{p^3}$ & $3$ & $p^2$ & Theorem \ref{thm:cyclic}\\
\addlinespace
$\Cpp$ & $\Cpp$ & $9$ & $(2p-1)p^2$ & Theorem \ref{thm:mixed}\\
 & $M_2$ & $4p+1$ & $(2p-1)p^2$ & Theorem \ref{thm:mixed}\\
\addlinespace
$M_2$ & $\Cpp$ & $4p+1$ & $(2p-1)(p-1)p^2$ & Theorem \ref{thm:M2}\\
 & $M_2$ & $4p^2-3p-1$ & $(2p-1)(p-1)p^2$ & Theorem \ref{thm:M2}\\
\addlinespace
$C_p^3$ & $C_p^3$ & $5$ & $(p^4+p^3-1)p^2$ & Theorem \ref{thm:elem}\\
 & $M_1$ & $2p+1$ & $(p^2+p-1)p^2$ & Theorem \ref{thm:elem}\\
\addlinespace
$M_1$ & $C_p^3$ & $2p+1$ & $(p^3-1)(p^2+p-1)p^2$ & Theorem \ref{thm:M1}\\
 & $M_1$ & $2p^2-p+3$ & $(2p^3-3p+1)p^2$ & Theorem \ref{thm:M1}\\
\bottomrule
\end{tabular}
\caption{The non-zero values of $\et(G,N)$ and $e(G,N)$ for groups of order $p^3$, $p>3$.}
\label{tab:main}
\end{table}

The table has a symmetry that is not visible in the definitions: $\et(G,N)$ and $|\Aut N|\,e(G,N)$ do not change when $G$ and $N$ are exchanged. For example, there are $4p+1$
skew braces with groups $(\Cpp,M_2)$, and also $4p+1$ with groups $(M_2,\Cpp)$. The two groups play very different roles in \eqref{eq:brace}, so this needs an explanation. The second theorem gives one.

\begin{maintheorem}\label{thm:duality}
Let $p>3$, and let $G$ and $N$ be groups of order $p^3$ that are not isomorphic. There is a bijection $B\mapsto\widehat B$ from the isomorphism classes of skew braces
with $(B,\circ)\cong G$ and $(B,+)\cong N$ to those with $(\widehat B,\circ)\cong N$ and $(\widehat B,+)\cong G$. It satisfies
$\widehat{\widehat B}\cong B$. Moreover $\widehat B$ can be taken on the same set as $B$, with the same maps $\lambda_a$ and the same automorphisms. Consequently, for all groups $G$ and $N$ of order $p^3$,
\begin{equation}\label{eq:sym}
\et(G,N)=\et(N,G),\qquad |\Aut N|\,e(G,N)=|\Aut G|\,e(N,G).
\end{equation}
\lean{exists_braceIsoClasses_equiv,lambdaFun_twist,TwistForm.IsDual.dual_dual,TwistForm.IsDual.isBraceMap_iff,eTilde_symm,hgsCount_symm}
\end{maintheorem}

Here $\lambda_a$ is the map $b\mapsto-a+a\circ b$ for $a\in B$.

\subsection*{Skew braces in terms of the maps \texorpdfstring{$\lambda_a$}{lambda}}
We use these maps throughout, because they give an equivalent definition of a skew brace. By definition $a\circ b=a+\lambda_a(b)$, so $+$ and the maps $\lambda_a$ determine $\circ$. If we add $-a$ on the left of \eqref{eq:brace}, we get
\[
\lambda_a(b+c)=(-a+a\circ b)+(-a+a\circ c)=\lambda_a(b)+\lambda_a(c).
\]
So \eqref{eq:brace} says exactly that each $\lambda_a$ is an automorphism of $(B,+)$; it is bijective because $(B,\circ)$ is a group. That $\circ$ is associative then says that
\begin{equation}\label{eq:lambdahom}
\lambda_{a\circ b}=\lambda_a\lambda_b\qquad(a,b\in B).
\end{equation}
\lean{lambdaFun_mul,lambdaAut_circ}
Conversely, let $(B,+)$ be a group with an automorphism $\lambda_a$ for each $a\in B$, and put $a\circ b=a+\lambda_a(b)$. If \eqref{eq:lambdahom} holds, then $B$ is a skew brace. This is the content of Theorem~\ref{thm:dictionary}, where the pairs $[a,\lambda_a]$ form a group.

So we can change the addition of a skew brace and keep the maps $\lambda_a$. If $\oplus$ is a new group operation on $B$, we put $a\odot b=a\oplus\lambda_a(b)$. Then $(B,\oplus,\odot)$ is a skew brace as soon as each $\lambda_a$ is an automorphism of $(B,\oplus)$ and $\lambda_{a\odot b}=\lambda_a\lambda_b$. This is how the duality works.

\subsection*{The idea of the duality}
The smallest example shows what happens. Let $B=\F^3$ with elements $(z;x,y)$, let $+$ be the usual addition and put
\[
u\circ u'=\bigl(z+z'+\tfrac12(xy'-yx');\;x+x',\;y+y'\bigr)\qquad\text{for } u=(z;x,y),\ u'=(z';x',y').
\]
Here $xy'$ is the product in $\F$. The map $\lambda_u$ adds $\frac12(xy'-yx')$ to the first coordinate of $u'$. It is linear in $u'$, and it depends only on $x$ and $y$, which are added in $u\circ u'$. So \eqref{eq:lambdahom} holds, and $B$ is a skew brace. The products $u\circ u'$ and $u'\circ u$ differ by $xy'-yx'$ in the first coordinate, so $\circ$ is not commutative. For $u'=u$ the additional term is $0$, so every $u\neq0$ has order $p$ in $(B,\circ)$. Hence $(B,\circ)\cong M_1$. Now keep the maps $\lambda_u$, and subtract the same term from the addition:
\[
u\oplus u'=\bigl(z+z'-\tfrac12(xy'-yx');\;x+x',\;y+y'\bigr).
\]
The maps $\lambda_u$ do not change $x'$ and $y'$, so they are also automorphisms for $\oplus$. The new second operation is $u\odot u'=u\oplus\lambda_u(u')=u+u'$, because the two terms cancel, and $\lambda_{u\odot u'}=\lambda_u\lambda_{u'}$ as before. So $\oplus$ is non-abelian, the second operation is abelian, and the two groups have changed places.

In this example the duality is only an exchange of $+$ and $\circ$, up to isomorphism: the map $u\mapsto-u$ carries $\circ$ to $\oplus$ and preserves the usual addition. In general $(B,\circ,+)$ is not a skew brace. But for every skew brace in Theorem~\ref{thm:duality} there is
exactly one alternating form on $B/Z$, with values in a central subgroup $Z$ of order $p$, that makes the non-abelian operation abelian when it is added to $+$ and the maps $\lambda_a$ are kept. It always exchanges the two groups. Example~\ref{ex:notbiskew} is a case where this is not visible at first sight.
The same idea shortens the classification: the skew braces with additive group $M_2$ and $M_1$ are obtained from those with additive group $\Cpp$ and $C_p^3$ by a change of the addition (Sections~\ref{sec:M2} and~\ref{sec:M1}).
There $\circ$ is kept and the maps $\lambda_a$ change, while the duality keeps the maps $\lambda_a$ and changes $\circ$.

\subsection*{The story of these results}
The author found the numbers in Table~\ref{tab:main} during doctoral research, which was completed in 2018 \cite{NZ18}. The thesis organises the regular subgroups of the holomorphs case by case. Most of the work consists of intricate calculations, held together by a few group-theoretic
observations. Such a classification by hand soon becomes cumbersome. The symmetry of the tables was noticed then, but it could be explained only in special cases.

In recent years generative AI, combined with proof assistants such as Lean, has been used with success in mathematics. AI systems have solved olympiad problems with proofs that Lean checks \cite{AlphaProof}, have found new constructions in several areas \cite{GGTW25}, and have
helped to complete the formal proof of the optimal sphere packing in dimension $8$ \cite{SP26}. In the last months of 2026 they reached famous open problems. Lean proofs were released of the Riemann hypothesis \cite{LeanRH}, of the main part of the conjecture of Birch and Swinnerton-Dyer \cite{QuantaBSD}, and of the $abc$ and Beal conjectures \cite{SutherlandABC,SutherlandBeal}, and they were checked independently. For a result on the Navier--Stokes equations \cite{NewtonNS} it is disputed whether the Lean proof corresponds to the written one \cite{NSLost}.
In all these cases a model searches for the argument, and Lean checks it. A formal proof shows that a theorem is true, but it need not show why, and experts are still working to understand these proofs.

Progress of this kind was the reason to return to the thesis. Our problem is much smaller, and we use the same tools with a different aim. The plan was to formalise the results of the thesis with the help of AI, to use this to find shorter proofs that a person can read, and to build a way of working that makes further progress on skew braces faster.

This paper is the result. A thesis of about $200$ pages, which also contains background material, has become a paper of fewer than forty pages. Lean checks the main theorems. The computer algebra system GAP enumerates small cases; it exposed two wrong values, and it was used to test
statements before we tried to prove them. The symmetry now has an explanation, and we know that it does not extend to all groups of order $p^4$. A companion paper \cite{NZproc} describes how the work was organised, with the AI models, the time and the cost, so that others can use the same method.

\subsection*{Earlier work and what is new}
The complete Theorem~\ref{thm:main} is due to the author's thesis \cite{NZ18}. The case $N=M_1$ was published in \cite{NZ19}.
The case $N=C_{p^3}$ goes back to Rump \cite{Rum07b} for skew braces and to Kohl \cite{Koh98} for Hopf--Galois
structures, and Bachiller \cite{Bac15} classified the skew braces of order $p^3$ with abelian additive group. Those
proofs treat many cases one by one. The following is new here.
\begin{enumerate}[leftmargin=2em]
\item \emph{A short classification.} For $N=\Cpp$ the thesis lists fourteen families of regular subgroups. We replace them by one family with five parameters and one equation
(Theorem~\ref{thm:family}). The other non-cyclic groups are treated by the same method.
\item \emph{The duality.} In \cite{NZ18} the formulas \eqref{eq:sym} were read off from the final tables and explained in part, for skew
braces built from semidirect products. It was asked to what extent they hold for $p$-groups. Theorem~\ref{thm:duality} explains them at order $p^3$ without using the numbers in the tables. To our
knowledge it is new. Proposition~\ref{prop:fail} shows that they fail at order $p^4$, for every $p>3$. Proposition~\ref{prop:cyclic} shows that they hold for the two non-cyclic groups of order $p^n$, $3\le n<p$, that have a cyclic subgroup of index $p$.
\item \emph{A formal proof.} Theorems~\ref{thm:main} and~\ref{thm:duality} are checked by the Lean theorem prover \cite{Lean4}, with its library
Mathlib \cite{Mathlib}. Section~\ref{sec:lean} says exactly what is formalised.
\item \emph{Corrections.} Two values for $p=3$ in \cite{NZ18} are corrected in Section~\ref{sec:small}.
\end{enumerate}

Skew braces that remain skew braces when $+$ and $\circ$ are exchanged are called \emph{bi-skew}. They were introduced by Childs \cite{Chi19}, who proved the second formula in \eqref{eq:sym} for
the Hopf--Galois structures that they give, and were studied further by Caranti \cite{Car20}. Not all skew braces of order $p^3$ are bi-skew; Proposition~\ref{prop:biskewcount} counts them.
To make a non-abelian addition abelian by half of its commutator is an old idea of Baer \cite{Bae38}. It was recently applied to skew braces in \cite{EGGK26}, and in the other direction in \cite{Dam26}, with $\circ$ kept fixed.

\subsection*{How to read this paper}
We use only basic group theory: Sylow's theorem, semidirect products, and matrices over $\F$. The results of Section~\ref{sec:prelim} are standard. Sections~\ref{sec:cyclic}
to~\ref{sec:M1} treat the five additive groups. In each case we first conjugate a regular subgroup into $N\rtimes P$, where $P$ is a Sylow $p$-subgroup of $\Aut(N)$ and consists of
unitriangular matrices. Then we read off the parameters, and count orbits. Section~\ref{sec:first} shows all steps of this method for groups of order $p^2$, where they take one page. We recommend to read it first. A reader who is interested only in the duality can go from Section~\ref{sec:prelim} directly to Section~\ref{sec:duality}, which uses only
a few short facts from the sections in between. Section~\ref{sec:geometry} describes the results in geometric language, and is not used elsewhere.

Every numbered statement has a label. A green label gives the names of the Lean theorems that prove it. An orange label says what is not proved in Lean, and why. Readers who are interested in formalisation can look up the green names in the public Lean project, which is linked in Section~\ref{sec:lean}. There they can check the exact formal statement, rerun the proof, or use the theorem in their own work. Section~\ref{sec:lean} also says how the formal statements differ from the text.

\section{Skew braces and regular subgroups}\label{sec:prelim}

We recall the standard dictionary and fix notation. All groups are finite.

\subsection{Regular subgroups of the holomorph}
Let $N$ be a group, written additively even if it is not abelian. Its holomorph is $\Hol(N)=N\rtimes\Aut(N)$. We write
its elements as $[v,\alpha]$, so that
\[
[v,\alpha][w,\beta]=[v+\alpha(w),\,\alpha\beta],\qquad [v,\alpha]\cdot w=v+\alpha(w)\quad(w\in N).
\]
A subgroup $H\le\Hol(N)$ is \emph{regular} if it acts simply transitively on $N$. Equivalently, $H\to N$, $h\mapsto
h\cdot0$, is a bijection. \lean{isRegular_iff_bijective}
So a regular subgroup contains, for each $u\in N$, exactly one element of the form $[u,\lambda_u]$, and
\begin{equation}\label{eq:lambda}
H=\{[u,\lambda_u]:u\in N\},\qquad \lambda_u\lambda_v=\lambda_{u\circ v},\quad\text{where } u\circ v:=u+\lambda_u(v).
\end{equation}
In words: to give a regular subgroup is to attach to each point $u$ an automorphism $\lambda_u$ of $N$, in such a way that the products are consistent. The element $[u,\lambda_u]$ moves $0$ to $u$, and it moves $v$ to $u\circ v$. If all $\lambda_u$ are $1$, then $H$ is the group of
translations, and $\circ$ is the addition of $N$.

\begin{theorem}[{\cite{GV17,Bac16}}]\label{thm:dictionary}
The map $H\mapsto(N,+,\circ)$ given by \eqref{eq:lambda} is a bijection from the regular subgroups of $\Hol(N)$ to the
skew braces with additive group $(N,+)$, and $(N,\circ)\cong H$. Two of these skew braces are isomorphic if and only if
the regular subgroups are conjugate under $\Aut(N)$.
\lean{braceOfRegular_toSubgroup,toSubgroup_braceOfRegular,autConj_iff_nonempty_braceIso}
\end{theorem}

Hence $\et(G,N)$ is the number of $\Aut(N)$-orbits of regular subgroups of $\Hol(N)$ isomorphic to $G$.
\lean{eTilde_eq_card_braceIsoClasses}
Let $e'(G,N)$ be the number of these subgroups themselves.

\begin{theorem}[Greither--Pareigis \cite{GP87}, Byott \cite{Byo96}]\label{thm:byott}
If $|G|=|N|$, then $\displaystyle e(G,N)=\frac{|\Aut G|}{|\Aut N|}\,e'(G,N)$.
\notlean{quoted from the literature. It needs Hopf--Galois theory for field extensions. In Lean the formula is the definition of $e(G,N)$}
\end{theorem}

\subsection{Reduction to a Sylow subgroup}
The next lemma is standard, and we use it for every type.

\begin{lemma}\label{lem:sylow}
Let $N$ be a $p$-group and let $P$ be a Sylow $p$-subgroup of $\Aut(N)$. Every regular subgroup of $\Hol(N)$ is
conjugate under $\Aut(N)$ to a subgroup of $N\rtimes P$. If $P$ is normal in $\Aut(N)$, then $N\rtimes P$ contains every
regular subgroup.
\lean{exists_autConj_le_holSubgroup,le_holSubgroup_of_normal}
\end{lemma}
\begin{proof}
A regular subgroup $H$ has order $|N|$, so it is a $p$-group, and $N\rtimes P$ is a Sylow $p$-subgroup of $\Hol(N)$.
By Sylow's theorem $gHg^{-1}\le N\rtimes P$ for some $g=[v,\alpha]=[v,1][0,\alpha]$. Since $[v,1]\in N\rtimes P$, we may
replace $g$ by $[0,\alpha]$. If $P$ is normal in $\Aut(N)$, then $N\rtimes P$ is normal in $\Hol(N)$, and it is the
only Sylow $p$-subgroup.
\end{proof}

\subsection{The groups of order \texorpdfstring{$p^3$}{p3}}
Let $p$ be odd. The classification of the groups of order $p^3$ is classical; see \cite[Chapter~I, \S14]{Hup67} or
\cite[Section~5.5]{DF04}. The orders of their automorphism groups are also well known, see \cite[Chapter~3]{NZ18}:
\begin{center}
\begin{tabular}{lll}
\toprule
Group & Relations & Order of the automorphism group\\
\midrule
$C_{p^3}$ & $\sigma^{p^3}=1$ & $p^2(p-1)$\\
$\Cpp$ & $\sigma^{p^2}=\tau^p=1$, $\tau\sigma=\sigma\tau$ & $p^3(p-1)^2$\\
$C_p^3$ & elementary abelian & $(p^3-1)(p^3-p)(p^3-p^2)$\\
$M_1$ & $\rho^p=\sigma^p=\tau^p=1$, $\rho$ central, $\tau\sigma=\rho\sigma\tau$ & $p^3(p-1)(p^2-1)$\\
$M_2$ & $\sigma^{p^2}=\tau^p=1$, $\tau\sigma=\sigma^{1+p}\tau$ & $p^3(p-1)$\\
\bottomrule
\end{tabular}
\end{center}
These facts are also proved in Lean.
\lean{mulEquiv_of_card_eq_prime_cube,card_mulAutCp3,card_mulAut_Cp2xCp,card_mulAut_CpCubed,card_mulAut_M1,card_mulAut_M2}

\subsection{Orders of elements}
Table~\ref{tab:main} falls into three blocks: the two groups of a skew brace always have the same exponent. This is a general fact for small orders.

\begin{proposition}\label{prop:orders}
Let $B$ be a skew brace of order $p^n$ with $n<p$. Then every element of $B$ has the same order in $(B,+)$ and in $(B,\circ)$.
\lean{orderOf_circElem}
\notlean{the case that $(B,+)$ is not abelian. It needs P.~Hall's theory of regular $p$-groups, and no formal proof uses it}
\end{proposition}
This is known. It follows from the correspondence of Trappeniers between skew braces and post-Lie rings \cite[Theorem~1.1 and Proposition~5.13]{Tra24}. If $(B,+)$ is abelian, it holds for every $n$, provided that the rank of $(B,+)$ is less than $p-1$ \cite{Bac16,CDC21}. We give a direct proof with groups only.

\emph{The case that $(B,+)$ is abelian.} This case needs only a formula. Let $a\in B$ and $\alpha=\lambda_a$, and let $q=p^k$ with $k\ge1$. The $q$-th power of $a$ in $(B,\circ)$ is
\[
a+\alpha(a)+\dots+\alpha^{q-1}(a)=qa+\binom q2(\alpha-1)(a)+\binom q3(\alpha-1)^2(a)+\dots+\binom qn(\alpha-1)^{n-1}(a).
\]
The sum on the right stops here, because $(\alpha-1)^n=0$: the order of $\alpha$ is a power of $p$, so $\alpha-1$ makes every non-zero invariant subgroup of $(B,+)$ smaller, and $|B|=p^n$. As $n<p$, all the binomial coefficients in the formula are divisible by $q$. So the right side is
\[
q\,u(a)=u(qa),\qquad u=1+m_1(\alpha-1)+\dots+m_{n-1}(\alpha-1)^{n-1},\quad m_i\in\Z .
\]
The map $u$ is invertible, because $u-1$ is nilpotent. So the $q$-th power of $a$ in $(B,\circ)$ is $0$ if and only if $qa=0$, as claimed. For $n=p$ the term $\binom pp(\alpha-1)^{p-1}(a)$ has the coefficient $1$, and the statement can fail.

If $(B,+)$ is not abelian, there is no such formula, and we use a theorem of P.~Hall. The following proof covers both cases.
\begin{proof}
We may assume $n\ge1$. Let $N=(B,+)$ and $a\in B$, and put $\alpha=\lambda_a$. As $a\mapsto\lambda_a$ is a homomorphism on the $p$-group $(B,\circ)$, the order of $\alpha$ is a power of $p$. In $\Hol(N)$ let $g=[a,\alpha]$, and write $\alpha$ also for $[0,\alpha]$. Then $g=[a,1]\,\alpha$. The order of $a$ in $(B,\circ)$ is the order of $g$, and the order of $a$ in $(B,+)$ is the order of $[a,1]=g\alpha^{-1}$.

Both elements lie in the $p$-group $X=N\rtimes\langle\alpha\rangle$. Its commutator subgroup is contained in $[N,X]$, because $X/[N,X]$ is generated by a central subgroup and the image of $\alpha$. As $X$ is a $p$-group, $[N,X]$ is a proper subgroup of $N$, and each further term of the lower central
series is a proper subgroup of the one before, until the trivial group is reached. So $X$ has nilpotency class at most $n$. As $n<p$, the group $X$ is regular in the sense of P.~Hall \cite[Chapter~III, 10.2 and 10.6]{Hup67}. For $x,y\in X$ and $q=p^k$ we then have
\[
x^{q}=y^{q}\quad\text{if and only if}\quad (xy^{-1})^{q}=1 .
\]
With $x=g$ and $y=\alpha$ this says: $qa=0$ if and only if $g^q=\alpha^q$. It remains to see that $g^q=\alpha^q$ if and only if $g^q=1$. If $g^q=\alpha^q$, then $g^q$ fixes the point $0$, and it belongs to a regular subgroup, so $g^q=1$. If $g^q=1$, then its automorphism part $\alpha^q$ is $1$ too.
\end{proof}

So for $p>3$ the groups of order $p^3$ can only occur together in the blocks $\{C_{p^3}\}$, $\{\Cpp,M_2\}$ and $\{C_p^3,M_1\}$. This explains all zeros in Table~\ref{tab:main}. In the classification below we obtain them again, because the calculation also gives the types. For $p=3$ the statement fails for $n=3$, see
Section~\ref{sec:small}.

\subsection{The method, and a first example}\label{sec:first}
We use the same four steps for every additive group $N$:
\begin{enumerate}[leftmargin=2em]
\item By Lemma~\ref{lem:sylow} we may assume that every $\lambda_u$ lies in a Sylow subgroup $P$ of $\Aut(N)$. We write its elements as matrices with a few entries.
\item By \eqref{eq:lambda}, $\lambda$ is a homomorphism on $(N,\circ)$, so it is determined by its values on two or three generators of this group. This gives a list with few parameters. Note that the operation here is $\circ$, and not $+$: in general $\lambda_{u+v}$ is neither $\lambda_u\lambda_v$ nor $\lambda_v\lambda_u$ (see Lemma~\ref{lem:biskew}).
\item We find the isomorphism type of each group in the list.
\item We determine how $\Aut(N)$ changes the parameters, and count the orbits. This gives $\et$. The number of all regular subgroups gives $e'$, and with Theorem~\ref{thm:byott} it gives $e$.
\end{enumerate}

We show this for $N=\F^2$, where $p$ is odd. The result is used again later.

\begin{example}[Order $p^2$]\label{ex:p2}
\emph{Step 1.} Let $\alpha$ be the map $(x,y)\mapsto(x,\,y+x)$, and let $P=\langle\alpha\rangle$. It has order $p$, and it is a Sylow $p$-subgroup of $\GL_2(\F)$. If we write the coordinates in the order $(y,x)$, then $\alpha$ is the upper triangular matrix $\begin{pmatrix}1&1\\0&1\end{pmatrix}$. Let $H\le N\rtimes P$ be regular, and let $\lambda_{(x,y)}=\alpha^{B(x,y)}$. Then
\begin{equation}\label{eq:firstcirc}
(x,y)\circ(x',y')=\bigl(x+x',\;y+y'+B(x,y)\,x'\bigr).
\end{equation}

\emph{Step 2.} Put $e_1=(1,0)$ and $e_2=(0,1)$, so $\alpha$ fixes $e_2$ and sends $e_1$ to $e_1+e_2$. The group $H$ contains one element $[e_1,\alpha^b]$ over $e_1$ and one element $[e_2,\alpha^k]$ over $e_2$. A group of order $p^2$ is abelian, so these two elements commute. Their products are $[e_1+e_2,\alpha^{b+k}]$ and $[e_2+e_1+ke_2,\alpha^{b+k}]$. So $k=0$, and
\[
H=H_b=\langle\,[e_2,1],\;[e_1,\alpha^b]\,\rangle,\qquad b\in\F.
\]
The elements of $H_b$ are the products $[e_1,\alpha^b]^x[e_2,1]^j$. Their first coordinate is $x$ and their automorphism is $\alpha^{bx}$. So $B(x,y)=bx$. Conversely, for each $b$ the two generators commute, and $H_b$ is regular. So there are $p$ regular subgroups in $N\rtimes P$, with one parameter $b$.

\emph{Step 3.} An element of $N\rtimes P$ is a unipotent $3\times3$ matrix $1+M$, and $M^3=0$. So $(1+M)^p=1+M^p=1$ for $p\ge3$. Hence $H_b\cong C_p^2$ for all $b$.

\emph{Step 4.} The map $(x,y)\mapsto(x,ny)$ changes $b$ to $nb$. So there are two orbits, $b=0$ and $b\neq0$, and up to isomorphism two skew braces: the trivial one, and
\[
(x,y)\circ(x',y')=(x+x',\;y+y'+xx').
\]
To count all regular subgroups, note that for $b\neq0$ the maps $\lambda_u$ of $H_b$ fix exactly one line through $0$, the line $x=0$. There are $p+1$ lines, and all look the same. So $e'(C_p^2,C_p^2)=1+(p+1)(p-1)=p^2$.

\emph{A curve.} For $b=1$ the powers of $(1,0)$ for $\circ$ are the points $\bigl(x,\frac{x(x-1)}2\bigr)$. They lie on a parabola. This is where the terms $\frac{x(x-1)}2$ in the formulas below come from. The generators alone do not show these terms. They appear when we write down the element of $H$ over every point.
\notlean{it shows the method in a small case, and no formal proof uses it}
\end{example}

\section{Additive group \texorpdfstring{$C_{p^3}$}{C(p3)}}\label{sec:cyclic}

\begin{theorem}[Rump \cite{Rum07b}, Kohl \cite{Koh98}]\label{thm:cyclic}
Let $p>3$. Then $\et(C_{p^3},C_{p^3})=3$ and $e(C_{p^3},C_{p^3})=p^2$. If $G\not\cong C_{p^3}$, then
$\et(G,C_{p^3})=e(G,C_{p^3})=0$.
\lean{eTilde_Cp3_Cp3,hgs_Cp3_Cp3,eTilde_eq_zero_Cp3,hgsCount_eq_zero_Cp3}
\end{theorem}

\begin{proof}
Let $N=\Z/p^3$. Then $\Aut(N)=(\Z/p^3)^\times$ is abelian. Its Sylow $p$-subgroup $P=1+p\Z/p^3$ is cyclic of order
$p^2$. By Lemma~\ref{lem:sylow} every regular subgroup lies in $N\rtimes P$.

For $\beta\in P$ and $k\ge0$ put $s_k(\beta)=1+\beta+\dots+\beta^{k-1}$. Then
\begin{equation}\label{eq:cycpow}
[v,\beta]^k=[s_k(\beta)\,v,\;\beta^k].
\end{equation}
Since $p$ is odd and $\beta\equiv1\pmod p$, the numbers $s_k(\beta)$ and $k$ are divisible by the same powers of $p$, up
to $p^3$. This is clear for $\beta=1$. Otherwise lift $\beta$ to an integer $b\equiv1\pmod p$ with $b\neq1$, and use
$v_p(b^k-1)=v_p(b-1)+v_p(k)$.

\emph{Regular subgroups.} Let $\beta\in P$ and $H_\beta=\langle[1,\beta]\rangle$. By \eqref{eq:cycpow},
$[1,\beta]^k\cdot0=s_k(\beta)$, which is $0$ only if $p^3\mid k$. As $\beta^{p^3}=1$, the group $H_\beta$ is cyclic of order $p^3$, and it is regular.
Conversely, a regular subgroup $H$ contains an element $[1,\beta]$ with $\beta\in P$. So $H_\beta\le H$, and both
have order $p^3$. As this $\beta$ is unique, the regular subgroups are exactly the $p^2$ subgroups $H_\beta$, and
all are cyclic. So $e=e'=p^2$.

\emph{Orbits.} The conjugate of $H_\beta$ by a unit $\mu$ is generated by $[\mu,\beta]$. It equals $H_{\beta'}$, where
$[1,\beta']=[\mu,\beta]^k$ for some $k$. By \eqref{eq:cycpow} this says $\mu\,s_k(\beta)=1$ and $\beta'=\beta^k$. Hence $p\nmid k$, and
$\langle\beta'\rangle=\langle\beta\rangle$. Conversely, if $\beta'=\beta^k$ with $p\nmid k$, then $s_k(\beta)$ is a unit
and $\mu=s_k(\beta)^{-1}$ conjugates $H_\beta$ to $H_{\beta'}$. So the orbits correspond to the subgroups of $P$, a cyclic
group of order $p^2$. There are three.
\end{proof}

\section{Additive group \texorpdfstring{$C_{p^2}\times C_p$}{C(p2) x C(p)}}\label{sec:mixed}

Throughout this section $p>3$ and $N=\Z/p^2\times\Z/p$. We put $e_1=(1,0)$ and $e_2=(0,1)$.

\begin{theorem}\label{thm:mixed}
Let $p>3$. Then
\begin{align*}
\et(\Cpp,\Cpp)&=9, & e(\Cpp,\Cpp)&=(2p-1)p^2,\\
\et(M_2,\Cpp)&=4p+1, & e(M_2,\Cpp)&=(2p-1)p^2,
\end{align*}
and $\et(G,\Cpp)=e(G,\Cpp)=0$ for every other group $G$.
\lean{eTilde_Cp2xCp_Cp2xCp,eTilde_M2_Cp2xCp,hgs_Cp2xCp_Cp2xCp,hgs_M2_Cp2xCp,eTilde_eq_zero_Cp2xCp,hgsCount_eq_zero_Cp2xCp}
\end{theorem}

The proof has four steps: we list the regular subgroups, find their isomorphism types, describe the action of $\Aut(N)$ on
the list, and count orbits.

\subsection{Automorphisms}
Let $Z=\langle pe_1\rangle$, a subgroup of order $p$. We identify $N/Z$ with $\F^2$ and write $(x,y)$ for the class of
$xe_1+ye_2$. For $r\in\F$, the element $r\,pe_1\in Z$ is well defined. Every automorphism of $N$ has the form
\begin{equation}\label{eq:aut}
\alpha:\; e_1\mapsto l\,e_1+m\,e_2,\qquad e_2\mapsto r\,pe_1+n\,e_2
\qquad\bigl(l\in(\Z/p^2)^\times,\ n\in\F^\times,\ r,m\in\F\bigr),
\end{equation}
and these are all distinct. \lean{autMat_bijective}
The map $\alpha\mapsto(l\bmod p,\,n)$ is a homomorphism onto $\F^\times\times\F^\times$. Its kernel $P$ has order $p^3$, so it is
the normal Sylow $p$-subgroup of $\Aut(N)$. \lean{sylowAutCp2xCp_normal}
We write $(A,B,C)$, with $A,B,C\in\F$, for the element of $P$ with
\begin{equation}\label{eq:act}
(A,B,C)\cdot v=v+(Av_1+Cv_2)\,pe_1+Bv_1\,e_2,\qquad v=v_1e_1+v_2e_2 .
\end{equation}
As a map on pairs $(v_1,v_2)$, the element $(A,B,C)$ adds $Bv_1$ to the second coordinate, and $(Av_1+Cv_2)p$ to the first. Composition gives \lean{sylAut_mul}
\begin{equation}\label{eq:mul}
(A,B,C)(A',B',C')=(A+A'+CB',\;B+B',\;C+C').
\end{equation}
In particular $P$ acts trivially on $Z$, and on $N/Z$ it acts through the entry $B$ alone. The term $CB'$ appears because the second factor first adds $B'v_1$ to the second coordinate, and the first factor then sends it to $CB'v_1\,pe_1$.

\begin{lemma}\label{lem:powers}
Let $v\in N$ and $\alpha\in P$. Then $[v,\alpha]^p=[pv,1]$. \lean{hol_cp2xCp_pow_p}
\end{lemma}
\begin{proof}
Put $J=\alpha-1$, an endomorphism of $N$. By \eqref{eq:act}, $pJ=0$ and $J^3=0$. Therefore
\[
\sum_{j=0}^{p-1}\alpha^j(v)=pv+\tbinom p2Jv+\tbinom p3J^2v=pv,\qquad
\alpha^p=1+pJ+\tbinom p2J^2=1,
\]
because $p$ divides $\binom p2$ and $\binom p3$ for $p>3$.
\end{proof}

This lemma is the only place in this section where $p=3$ must be excluded.

\subsection{The regular subgroups}

\begin{theorem}\label{thm:family}
The regular subgroups of $\Hol(N)$ correspond one-to-one to the vectors
\[
(a,b,c,s,t)\in\F^5\quad\text{with}\quad bt=0 .
\]
The subgroup $H(a,b,c,s,t)$ consists of the elements $[u,\lambda(x,y)]$, where $u\in N$ has class $(x,y)$ in $N/Z$ and
\begin{equation}\label{eq:family}
\lambda(x,y)=\Bigl(ax+sy+b(c-s)\tfrac{x(x-1)}2,\;\;bx,\;\;cx+ty\Bigr).
\end{equation}
In particular there are $(2p-1)p^3$ regular subgroups.
\lean{cp2xCpSubgroup_bijective,mem_cp2xCpSubgroup,card_param}
\end{theorem}

The parameters are the values of $\lambda$ at $e_1$ and $e_2$:
\begin{equation}\label{eq:gens}
\lambda(1,0)=(a,b,c),\qquad\lambda(0,1)=(s,0,t).
\end{equation}
They have the following meaning.
\begin{itemize}
\item The entry $b$ describes the action on the quotient $N/Z\cong\F^2$. The quotient of $H$ is the group $H_b$ of Example~\ref{ex:p2}.
\item The equation $bt=0$ says that the two automorphisms in \eqref{eq:gens} commute.
\item The difference $c-s$ measures the commutator of $H$: for the elements $g,h$ of $H$ over $e_1,e_2$, the commutator $ghg^{-1}h^{-1}$ is the translation by $(c-s)\,pe_1$. We shall see that $H$ is abelian exactly when $c=s$.
\item The term with $\frac{x(x-1)}2$ is the correction along the parabola in Example~\ref{ex:p2}. It is there only if $b\neq0$ and $c\neq s$.
\end{itemize}

\begin{proof}
\emph{Every regular subgroup is in the list.} Let $H=\{[u,\lambda_u]\}$ be regular. By Lemma~\ref{lem:sylow}, $\lambda_u\in P$
for all $u$. By Lemma~\ref{lem:powers}, $H$ contains $[e_1,\lambda_{e_1}]^p=[pe_1,1]$, so $[z,1]\in H$ for all $z\in Z$.
\lean{inl_mulP_mem}
Then $[z,1][u,\lambda_u]=[z+u,\lambda_u]$ shows that $\lambda_u$ depends only on the class of $u$ in $N/Z$.
\lean{right_eq_of_redP_eq}
The subgroup $\{[z,1]:z\in Z\}$ is central in $N\rtimes P$. As in \eqref{eq:firstcirc}, the quotient of $H$ by it is
the set $\F^2$ with the operation
\begin{equation}\label{eq:quot}
(x,y)\circ(x',y')=\bigl(x+x',\;y+y'+B(x,y)\,x'\bigr),
\end{equation}
where $B(x,y)$ is the middle entry of $\lambda(x,y)$, and $\lambda:(\F^2,\circ)\to P$ is a homomorphism.

By Step~2 of Example~\ref{ex:p2}, $B(x,y)=bx$ for some $b\in\F$. In particular $B(0,1)=0$, so \eqref{eq:gens} holds for some
$a,b,c,s,t\in\F$.

The group \eqref{eq:quot} is abelian, so $\lambda(1,0)$ and $\lambda(0,1)$ commute. By \eqref{eq:mul} this means
\[
(a+s,\;b,\;c+t)=(a+s+tb,\;b,\;c+t),
\]
that is, $bt=0$. Finally, by \eqref{eq:quot} the product of $x$ copies of $(1,0)$ is $\bigl(x,\,b\frac{x(x-1)}2\bigr)$. Hence
\[
(x,y)=\underbrace{(1,0)\circ\dots\circ(1,0)}_{x}\circ\underbrace{(0,1)\circ\dots\circ(0,1)}_{j},\qquad j=y-b\,\tfrac{x(x-1)}2,
\]
where $j$ is read modulo $p$. We apply $\lambda$. By induction on $x$, \eqref{eq:mul} gives $(a,b,c)^x=\bigl(ax+bc\tfrac{x(x-1)}2,\,bx,\,cx\bigr)$, because each new factor adds $a+(cx)b$ to the first entry. So
\begin{align*}
\lambda(x,y)&=(a,b,c)^x\,(s,0,t)^j=\bigl(ax+bc\tfrac{x(x-1)}2,\;bx,\;cx\bigr)\,(sj,\,0,\,tj)\\
&=\bigl(ax+bc\tfrac{x(x-1)}2+sj,\;\;bx,\;\;cx+tj\bigr).
\end{align*}
Here $sj=sy-bs\frac{x(x-1)}2$, and $tj=ty$ because $bt=0$. This is \eqref{eq:family}. \lean{exists_cp2xCpParam_of_isRegular}

\emph{Every member of the list is regular.} Let $bt=0$ and define $\lambda$ by \eqref{eq:family}. The set $H(a,b,c,s,t)$ is
closed under multiplication if
\[
\lambda(x,y)\,\lambda(x',y')=\lambda(x+x',\;y+y'+bxx').
\]
The middle entries agree. In the third entry, the right side has the additional term $t\,bxx'=0$. In the first entry we use that $\frac{x(x-1)}2$ is additive up to $xx'$. So the right side has the additional terms $s\,bxx'+b(c-s)xx'=bc\,xx'$. By \eqref{eq:mul} the left side has the
additional term $(cx+ty)\,bx'=bc\,xx'+bt\,x'y$, and $bt=0$. \lean{cp2xCpLam_mul}
So $H(a,b,c,s,t)$ is a subgroup. It contains exactly one element $[u,\,\cdot\,]$ for each $u\in N$, so it is regular.
\lean{cp2xCpSubgroup_isRegular}

\emph{No repetitions.} By \eqref{eq:gens}, $H$ determines the parameters. \lean{cp2xCpSubgroup_injective}
There are $2p-1$ pairs $(b,t)$ with $bt=0$, and $a,c,s$ are free.
\end{proof}

By Theorem~\ref{thm:dictionary} we obtain all skew braces with additive group $N$. For $u,v\in N$ with classes
$(x,y)$ and $(x',y')$,
\[
u\circ v=u+v+\Bigl(\bigl(ax+sy+b(c-s)\tfrac{x(x-1)}2\bigr)x'+(cx+ty)\,y'\Bigr)pe_1+bxx'\,e_2 .
\]

\subsection{Isomorphism types}

\begin{proposition}\label{prop:types}
The group $H(a,b,c,s,t)$ is isomorphic to $\Cpp$ if $c=s$, and to $M_2$ if $c\ne s$.
\lean{cp2xCpSubgroup_iso_Cp2xCp,cp2xCpSubgroup_iso_M2}
\end{proposition}
\begin{proof}
Let $g=[e_1,\lambda(1,0)]$ and $h=[e_2,\lambda(0,1)]$. By Lemma~\ref{lem:powers}, $g^p=[pe_1,1]$ and $h^p=1$. So $g$ has order
$p^2$ and $h$ has order $p$. They generate $H$, since their images generate the quotient \eqref{eq:quot} and $g^p$ generates the
kernel. By \eqref{eq:act} and \eqref{eq:gens},
\[
gh=[e_1+e_2+c\,pe_1,\,\cdot\,],\qquad hg=[e_1+e_2+s\,pe_1,\,\cdot\,].
\]
The two automorphism parts are equal, because $bt=0$. So $hg=[(s-c)\,pe_1,1]\,gh$. As $[pe_1,1]=g^p$, and this element is central, we get $hgh^{-1}=g^{1+(s-c)p}$. If $c=s$, then $H$ is abelian of
order $p^3$ and exponent $p^2$. If $c\neq s$, choose $k$ with $k(s-c)=1$ in $\F$. Then $h^kgh^{-k}=g^{1+p}$, and these are the
relations of $M_2$.
\end{proof}

\begin{corollary}\label{cor:eprime}
We have $e'(\Cpp,N)=(2p-1)p^2$ and $e'(M_2,N)=(2p-1)(p-1)p^2$, and $e'(G,N)=0$ for every other $G$.
\lean{ePrime_Cp2xCp_Cp2xCp,ePrime_M2_Cp2xCp}
\end{corollary}

Together with Theorem~\ref{thm:byott} and $|\Aut(\Cpp)|=(p-1)\,|\Aut(M_2)|$, this proves the statements about $e$ in
Theorem~\ref{thm:mixed}.

\subsection{The action of \texorpdfstring{$\Aut(N)$}{Aut(N)} on the parameters}

\begin{proposition}\label{prop:conj}
Let $\alpha$ be the automorphism \eqref{eq:aut}, and read $l$ modulo $p$. Conjugation by $\alpha$ sends $H(a,b,c,s,t)$ to
$H(a',b',c',s',t')$, where
\begin{equation}\label{eq:conj}
\begin{gathered}
b'=\frac{bn}{l^2},\qquad t'=\frac{tl}{n^2},\qquad c'=\frac cn-\frac{tm}{n^2},\qquad s'=\frac sn-\frac{tm}{n^2},\\[3pt]
a'=\frac al-\frac{(c+s)m}{ln}+\frac{tm^2}{ln^2}+\frac{b(c-s)}{2l}\Bigl(\frac1l-1\Bigr)+\frac{rb}{l^2}.
\end{gathered}
\end{equation}
\lean{autMat_mul_sylAut_mul_inv,autConj_cp2xCpSubgroup_iff}
\end{proposition}
\begin{proof}
Evaluating both sides on $e_1$ and $e_2$, one finds
\begin{equation}\label{eq:conjP}
\alpha\,(A,B,C)\,\alpha^{-1}=\Bigl(A-\frac mn\,C+\frac rl\,B,\;\;\frac nl\,B,\;\;\frac ln\,C\Bigr).
\end{equation}
Conjugation sends $[u,\lambda(u)]$ to $[\alpha(u),\alpha\lambda(u)\alpha^{-1}]$. So the new map satisfies
$\lambda'(\alpha(u))=\alpha\lambda(u)\alpha^{-1}$. On $N/Z$, the points that $\alpha$ sends to $(1,0)$ and $(0,1)$ are
$\bigl(\frac1l,-\frac m{ln}\bigr)$ and $\bigl(0,\frac1n\bigr)$. So $\lambda'(1,0)$ and $\lambda'(0,1)$ are the conjugates of
\[
\lambda\bigl(\tfrac1l,-\tfrac m{ln}\bigr)=\Bigl(\frac al-\frac{sm}{ln}+\frac{b(c-s)}{2l}\Bigl(\frac1l-1\Bigr),\;\frac bl,\;\frac cl-\frac{tm}{ln}\Bigr),\qquad
\lambda\bigl(0,\tfrac1n\bigr)=\Bigl(\frac sn,\;0,\;\frac tn\Bigr).
\]
Now apply \eqref{eq:conjP}. By \eqref{eq:gens}, the entries of the first conjugate are $(a',b',c')$, and those of the second are $(s',0,t')$. For example, $s'=\frac sn-\frac mn\cdot\frac tn$ and $t'=\frac ln\cdot\frac tn$.
\end{proof}

Put $d=c-s$ and $D=at-cs$. From \eqref{eq:conj} we get
\begin{equation}\label{eq:inv}
d'=\frac dn,\qquad\text{and}\qquad D'=\frac D{n^2}\quad\text{if }b=0.
\end{equation}
\lean{cp2xCpConjParam_sub,cp2xCpConjParam_det}

\subsection{Counting the orbits}
Fix a non-square $\nu\in\F^\times$. By the \emph{class} of $x\in\F$ we mean its orbit under multiplication by non-zero
squares. There are three classes, with representatives $0,1,\nu$.

\begin{theorem}\label{thm:orbits}
Table~\ref{tab:orbits} lists representatives for the $\Aut(N)$-orbits on the regular subgroups of $\Hol(N)$, without
repetition. There are $9$ orbits with $c=s$ and $4p+1$ orbits with $c\neq s$.
\lean{card_orbits_of_eq,card_orbits_of_ne}
\notlean{the list of representatives as a separate statement. They are used in the proof of the numbers}
\end{theorem}

\begin{table}[ht]
\centering\small\setlength{\tabcolsep}{3.4pt}
\begin{tabular}{lllll}
\toprule
Type & Case & Invariant & Representatives $(a,b,c,s,t)$ & Orbits\\
\midrule
$\Cpp$ & $b\ne0$ & class of $bc$ & $(0,1,\varepsilon,\varepsilon,0)$, $\;\varepsilon\in\{0,1,\nu\}$ & $3$\\
$(c=s)$ & $b=0$, $t\neq0$ & class of $D$ & $(\varepsilon,0,0,0,1)$, $\;\varepsilon\in\{0,1,\nu\}$ & $3$\\
 & $b=t=0$, $c\neq0$ & & $(0,0,1,1,0)$ & $1$\\
 & $b=t=0$, $c=0$ & whether $a=0$ & $(0,0,0,0,0)$, $\;(1,0,0,0,0)$ & $2$\\
\midrule
$M_2$ & $b\neq0$ & $s/d$ and class of $bd$ & $(0,\varepsilon,w+1,w,0)$, $\;\varepsilon\in\{1,\nu\}$, $w\in\F$ & $2p$\\
$(c\ne s)$ & $b=0$, $t\ne0$ & $D/d^2$ & $(w,0,1,0,1)$, $\;w\in\F$ & $p$\\
 & $b=t=0$, other$^*$ & $s/d$ & $(0,0,w+1,w,0)$, $\;w\in\F$ & $p$\\
 & $b=t=0$, $a\neq0$, $c+s=0$ & & $(1,0,\frac12,-\frac12,0)$ & $1$\\
\bottomrule
\end{tabular}
\caption{Orbits of regular subgroups of $\Hol(\Cpp)$; here $d=c-s$ and $D=at-cs$. The case marked $^*$ is $a=0$ or $c+s\neq0$. By Theorem~\ref{thm:dictionary} the
representatives give all skew braces with additive group $\Cpp$, up to isomorphism.}
\label{tab:orbits}
\end{table}

\begin{proof}
By \eqref{eq:conj}, whether $b=0$ and whether $t=0$ does not change. Since $bt=0$, there are three cases. In each we
check that the quantity in the table is invariant, and that every parameter vector can be moved to the representative with the
same invariant. The representatives clearly have distinct invariants.

\emph{Case $b\neq0$, $t=0$.} Here $(c',s')=(c,s)/n$ and $b'=bn/l^2$. So the class of $bc$, the class of $bd$ and, if $d\ne0$, the
ratio $s/d$ are invariant. Conversely take $m=0$. For any $l$ and $n$, a suitable $r$ makes $a'=0$.
\begin{itemize}
\item If $c=s$, write $bc=\varepsilon l^2$ with $\varepsilon\in\{0,1,\nu\}$ and take $n=l^2/b$. Then $b'=1$ and $c'=s'=\varepsilon$.
\item If $c\neq s$, write $bd=\varepsilon l^2$ with $\varepsilon\in\{1,\nu\}$ and take $n=d$. Then $b'=\varepsilon$, $d'=1$ and $s'=s/d$.
\end{itemize}

\emph{Case $b=0$, $t\neq0$.} By \eqref{eq:inv} the class of $D$ and, if $d\neq0$, the quotient $D/d^2$ are invariant.
Conversely, for any $n$ take $l=n^2/t$ and $m=sn/t$. Then $t'=1$ and $s'=0$, so $c'=d/n$ and $a'=D/n^2$.
\begin{itemize}
\item If $c=s$, write $D=\varepsilon n^2$ with $\varepsilon\in\{0,1,\nu\}$. This gives $(\varepsilon,0,0,0,1)$.
\item If $c\ne s$, take $n=d$. This gives $(D/d^2,0,1,0,1)$.
\end{itemize}

\emph{Case $b=t=0$.} Here
\[
(c',s')=\frac{(c,s)}n,\qquad a'=\frac al-\frac{(c+s)m}{ln}.
\]
So the vanishing of $c+s$, the ratio $s/d$ if $d\neq0$, and, if $c+s=0$, the vanishing of $a$ are invariant.
\begin{itemize}
\item If $c+s\neq0$, choose $m$ to make $a'=0$. Then $n$ makes $c'=1$ if $c=s$, and $d'=1$ if $c\neq s$.
\item If $c+s=0$, then $a'=a/l$, so we can make $a'$ equal to $0$ or $1$. If $c=s$, then $c=s=0$, because $p$ is odd. If $c\ne s$, take
$n=d$. Then $(c',s')=(\frac12,-\frac12)$. With $a'=0$ this is the representative with $w=-\frac12$, and with $a'=1$ it is the last row.
\end{itemize}
Adding the last column gives $3+3+1+2=9$ and $2p+p+p+1=4p+1$.
\end{proof}

Theorem~\ref{thm:orbits} and Proposition~\ref{prop:types} give the values of $\et$ in Theorem~\ref{thm:mixed}, and complete
its proof.

\section{Additive group \texorpdfstring{$M_2$}{M2}}\label{sec:M2}

\begin{theorem}\label{thm:M2}
Let $p>3$. Then
\begin{align*}
\et(\Cpp,M_2)&=4p+1, & e(\Cpp,M_2)&=(2p-1)(p-1)p^2,\\
\et(M_2,M_2)&=4p^2-3p-1, & e(M_2,M_2)&=(2p-1)(p-1)p^2,
\end{align*}
and $\et(G,M_2)=e(G,M_2)=0$ for every other group $G$.
\lean{eTilde_Cp2xCp_M2,eTilde_M2_M2,hgs_Cp2xCp_M2,hgs_M2_M2,eTilde_eq_zero_M2,hgsCount_eq_zero_M2}
\end{theorem}

We do not start again from the beginning, because $M_2$ and $\Cpp$ can be put on the same set. The proof has three steps.
\begin{enumerate}[leftmargin=2em]
\item We write the product of $M_2$ as the addition of $\Cpp$ plus half of a commutator. Then the holomorphs of $M_2$ and of $\Cpp$ have the same regular subgroups (Lemma~\ref{lem:transport} and Proposition~\ref{prop:M2transport}). We know them from Section~\ref{sec:mixed}, so this gives $e'$ and $e$.
\item For $\et$ we need orbits. Fewer automorphisms preserve the product of $M_2$ than the addition of $\Cpp$. So an orbit of Section~\ref{sec:mixed} can split into several orbits, and we have to see into how many.
\item The number $\delta=c-s$, which measures the commutator of $\circ$, answers this. The automorphisms of $\Cpp$ can rescale $\delta$, and those of $M_2$ cannot. We show that for each of the $p$ values of $\delta$ there are equally many orbits (Proposition~\ref{prop:M2orbits}).
\end{enumerate}

\subsection{Two additions on one set}
We treat $M_2$ and $M_1$ together, since the same lemma is needed in Section~\ref{sec:M1}. Let $N^+$ be one of the groups $\Cpp$ and $C_p^3$, written additively. In the first case let $z_0=pe_1$. In the second case let $z_0=(1;0,0)$, where we write the elements of $\F^3$ as $(z;x,y)$. Let $Z=\langle z_0\rangle$. In both cases an element $u$ has a class $(x,y)\in\F^2=N^+/Z$. For $u,u'$ with classes $(x,y)$, $(x',y')$ put
\begin{equation}\label{eq:star}
\omega(u,u')=yx'-xy'\in\F,\qquad u*u'=u+u'+\tfrac12\,\omega(u,u')\,z_0 .
\end{equation}

\begin{lemma}[Two additions]\label{lem:transport}
Let $p$ be odd.
\begin{enumerate}[label=\textup{(\roman*)}]
\item $(N^+,*)$ is a group. It is isomorphic to $M_2$ if $N^+=\Cpp$, and to $M_1$ if $N^+=C_p^3$.
\item Its automorphism group is the group $K$ of all $\alpha\in\Aut(N^+)$ with $\alpha(Z)=Z$ for which the factor $e$ in $\alpha(z_0)=e\,z_0$ is equal to the determinant of $\alpha$ on $N^+/Z$.
\item $\Hol(N^+,*)$ and $N^+\rtimes K$ are the same group of permutations of the set $N^+$.
\end{enumerate}
\lean{exists_holTransport,exists_regSubTransport}
\end{lemma}
\begin{proof}
(i) The map $\omega$ is additive in each variable, and it is $0$ if one argument is in $Z$. So both ways to multiply $u,v,w$ give $u+v+w+\frac12(\omega(u,v)+\omega(u,w)+\omega(v,w))z_0$. As $\omega(u,u)=0$, the multiples $ku$ are the same for $*$ and for $+$. So $*$ is a group operation, with the exponent of $N^+$. We have
\begin{equation}\label{eq:starcomm}
u*v=v*u+\omega(u,v)\,z_0,
\end{equation}
so the commutator of $u$ and $v$ is $\omega(u,v)z_0$, and $*$ is not commutative. There is only one non-abelian group of order $p^3$ with exponent $p^2$, namely $M_2$, and only one with exponent $p$, namely $M_1$.

(ii) Let $\alpha$ be an automorphism of $*$. It maps commutators to commutators, so $\alpha(Z)=Z$ and $\alpha(\omega(u,v)z_0)=\omega(\alpha(u),\alpha(v))z_0$. As $u+v=u*v-\frac12\omega(u,v)z_0$, the map $\alpha$ also preserves $+$. Conversely, let $\alpha\in\Aut(N^+)$ with $\alpha(Z)=Z$. It multiplies $\omega$ by its determinant on $N^+/Z$, and it multiplies $z_0$ by $e$. By \eqref{eq:star} it preserves $*$ exactly when these factors agree.

(iii) For $u\in N^+$ let $D_u(v)=v+\frac12\omega(u,v)z_0$. This is an automorphism of $N^+$. It is the identity on $Z$ and on $N^+/Z$, so $D_u\in K$. By \eqref{eq:star}, $u*v=u+D_u(v)$. An element of $\Hol(N^+,*)$ is a map $v\mapsto u*\beta(v)=u+D_u\beta(v)$ with $\beta\in K$. This is the element $[u,D_u\beta]$ of $N^+\rtimes K$. For fixed $u$, both $\beta$ and $D_u\beta$ run through all of $K$, so the two groups are equal.
\end{proof}

Whether a group of permutations is regular does not depend on how we write its elements. So by (iii) the two holomorphs have the same regular subgroups, as long as these lie in $N^+\rtimes K$.

\subsection{The classification}
Now let $N^+=\Cpp$, with the notation of Section~\ref{sec:mixed}, and let $M_2$ be the group $(N^+,*)$. An automorphism \eqref{eq:aut} multiplies $z_0=pe_1$ by $l$, and it has determinant $ln$ on $N^+/Z$. So
\[
K=\Aut(M_2)\ \text{ is the group of the automorphisms \eqref{eq:aut} with } n=1,
\]
and it contains $P$.

\begin{proposition}\label{prop:M2transport}
The regular subgroups of $\Hol(M_2)$ are the regular subgroups of $\Hol(N^+)$. Two of them are conjugate under $\Aut(M_2)$ exactly when they are conjugate under $K$.
\lean{exists_regSub_M2_equiv}
\end{proposition}
\begin{proof}
By Lemma~\ref{lem:sylow}, every regular subgroup of $\Hol(N^+)$ lies in $N^+\rtimes P$, and so in $N^+\rtimes K=\Hol(M_2)$. The second statement holds because $\Aut(M_2)=K$.
\end{proof}

By Corollary~\ref{cor:eprime} we get $e'(\Cpp,M_2)=(2p-1)p^2$ and $e'(M_2,M_2)=(2p-1)(p-1)p^2$, and $e'(G,M_2)=0$ for every other
$G$. \lean{ePrime_M2} Together with Theorem~\ref{thm:byott} and $|\Aut(\Cpp)|=(p-1)\,|\Aut(M_2)|$, this proves the statements about $e$ in
Theorem~\ref{thm:M2}, and that $\et(G,M_2)=0$ for every other $G$.

\subsection{Counting the orbits}
The regular subgroups are the $H(a,b,c,s,t)$ of Theorem~\ref{thm:family}. Put $\delta=c-s$. By \eqref{eq:inv}, the automorphism \eqref{eq:aut} divides $\delta$ by $n$. So conjugation by $K$ does not change $\delta$.

\begin{proposition}\label{prop:M2orbits}
For each $d\in\F$, the regular subgroups with $\delta=d$ form $4p+1$ orbits under $K$. So there are $4p+1$ orbits with $c=s$, and $(p-1)(4p+1)$ orbits with $c\neq s$.
\lean{card_m2Orbits_of_eq,card_m2Orbits_of_ne,card_quot_fiber,card_quot_ne_zero}
\end{proposition}
\begin{proof}
\emph{The case $d\neq0$.} By Theorem~\ref{thm:orbits} there are $4p+1$ orbits of $\Aut(N^+)$ with $\delta\neq0$. We show that each of them contains exactly one orbit of $K$ with $\delta=d$. It contains a subgroup with $\delta=d$, because we can rescale $\delta$ by the choice of $n$. If it contains two such subgroups, then an automorphism $\alpha$ takes one to the other. It divides $\delta=d\neq0$ by $n$ and does not change it. So $n=1$ and $\alpha\in K$.

\emph{The case $d=0$.} The argument above fails, because now $\alpha$ can have any $n$. Instead, we give a bijection from the subgroups with $\delta=0$ to those with $\delta=1$ that respects conjugation by $K$. The idea is to keep $+$ and to add a multiple of $\omega$ to $\circ$. For $d\in\F$ and $H=\{[u,\lambda_u]\}$ put
\[
\tau_d(H)=\{[u,\lambda'_u]\},\qquad \lambda'_u(v)=\lambda_u(v)-\tfrac d2\,\omega\bigl(u,\lambda_u(v)\bigr)\,pe_1 .
\]
\begin{itemize}
\item \emph{This is again a regular subgroup.} Every $\lambda_u$ is the identity on $Z$ and has determinant $1$ on $N^+/Z$, so $\omega(\lambda_u(v),\lambda_u(w))=\omega(v,w)$. Hence
\[
\lambda'_u\lambda'_v(w)=\lambda_u\lambda_v(w)-\tfrac d2\,\omega\bigl(u+\lambda_u(v),\,\lambda_u\lambda_v(w)\bigr)\,pe_1=\lambda'_{u\circ v}(w).
\]
The points $u\circ v$ and $u+\lambda'_u(v)$ differ by an element of $Z$. As $\lambda_u$ and $\omega(u,\cdot)$ depend only on the class of $u$, so does $\lambda'_u$. So $\lambda'_u\lambda'_v=\lambda'_{u+\lambda'_u(v)}$, as required.
\item \emph{It adds $d$ to $\delta$.} The values of $\lambda'$ at $e_1$ and $e_2$ give the new parameters:
\begin{equation}\label{eq:twist}
\tau_d:\ (a,b,c,s,t)\mapsto\Bigl(a+\frac{bd}2,\;b,\;c+\frac d2,\;s-\frac d2,\;t\Bigr).
\end{equation}
\item \emph{It is a bijection}, with inverse $\tau_{-d}$.
\item \emph{It commutes with conjugation by $K$.} By Lemma~\ref{lem:transport}(ii), the elements of $K$ preserve $+$ and the map $(u,v)\mapsto\omega(u,v)\,pe_1$, and nothing else is used to define $\tau_d$. \lean{twistParam_val,twistParam_conjParam}
\end{itemize}
So $\tau_1$ gives a bijection from the orbits of $K$ with $\delta=0$ to those with $\delta=1$, and there are $4p+1$ of the latter.
\end{proof}

By Proposition~\ref{prop:types}, the subgroups with $c=s$ are isomorphic to $\Cpp$ and those with $c\neq s$ to $M_2$. So
Propositions~\ref{prop:M2transport} and~\ref{prop:M2orbits} give $\et(\Cpp,M_2)=4p+1$ and $\et(M_2,M_2)=(p-1)(4p+1)=4p^2-3p-1$. This
completes the proof of Theorem~\ref{thm:M2}.

The proof also shows why $4p+1$ appears both here and in Theorem~\ref{thm:mixed}: the skew braces with groups $(\Cpp,M_2)$ and those with groups $(M_2,\Cpp)$ are matched through the subgroups with $\delta=1$. This is a first sign of the symmetry that we explain in Section~\ref{sec:duality}.

\section{Additive group \texorpdfstring{$C_p^3$}{C(p)3}}\label{sec:elem}

\begin{theorem}\label{thm:elem}
Let $p>3$. Then
\begin{align*}
\et(C_p^3,C_p^3)&=5, & e(C_p^3,C_p^3)&=(p^4+p^3-1)p^2,\\
\et(M_1,C_p^3)&=2p+1, & e(M_1,C_p^3)&=(p^2+p-1)p^2,
\end{align*}
and $\et(G,C_p^3)=e(G,C_p^3)=0$ for every other group $G$.
\lean{eTilde_CpCubed_CpCubed,eTilde_M1_CpCubed,hgs_CpCubed_CpCubed,hgs_M1_CpCubed,eTilde_eq_zero_CpCubed,hgsCount_eq_zero_CpCubed}
\end{theorem}

Let $V=\F^3$, so that $\Aut(V)=\GL_3(\F)$. \lean{autCpCubed_apply}
We write the points of $V$ as $(z;x,y)$. Let $P$ be the group of the maps
\[
(A,B,C)\cdot(z;x,y)=(z+Ax+Cy;\;x,\;y+Bx),\qquad A,B,C\in\F .
\]
It satisfies \eqref{eq:mul}, and it is a Sylow $p$-subgroup of $\GL_3(\F)$. For later use we write out the product in $V\rtimes P$:
\begin{equation}\label{eq:VPmul}
\begin{aligned}
&[(z;x,y),(A,B,C)]\;[(z';x',y'),(A',B',C')]\\
&\qquad=\bigl[(z+z'+Ax'+Cy';\;x+x',\;y+y'+Bx'),\;(A+A'+CB',\;B+B',\;C+C')\bigr].
\end{aligned}
\end{equation}
 By Lemma~\ref{lem:sylow} every regular subgroup of
$\Hol(V)$ is conjugate to a subgroup of $V\rtimes P$. \lean{exists_autConj_right_eq_uniMat}

\begin{theorem}\label{thm:families}
Let $p$ be odd. The regular subgroups of $\Hol(V)$ contained in $V\rtimes P$ are the following, without repetition.
\begin{enumerate}[label=\textup{(\Roman*)}]
\item For $(a,b,c,s,t)\in\F^5$ with $bt=0$, the subgroup with
\[
\lambda(z;x,y)=\Bigl(ax+sy+b(c-s)\tfrac{x(x-1)}2,\;bx,\;cx+ty\Bigr).
\]
\item For $\kappa\in\F^\times$ and $q,r,w\in\F$, the subgroup with
\[
\lambda(z;x,y)=(wx+rj,\;j,\;0),\qquad j=\frac1\kappa\Bigl(z-ry-qx-w\tfrac{x(x-1)}2\Bigr).
\]
\end{enumerate}
\lean{exists_fam_of_isRegular,mem_famOne,mem_famTwo,famOne_isRegular,famTwo_isRegular,famOne_injective,famTwo_injective,famOne_ne_famTwo}
\end{theorem}

Put $\rho=(1;0,0)$, $\sigma=(0;1,0)$, $\tau=(0;0,1)$ and $Z=\langle\rho\rangle$. The group $P$ fixes $\rho$, and on $V/Z=\F^2$ it acts through
the entry $B$ alone. The proof has four steps: we list the regular subgroups in $V\rtimes P$, find their types, pass from $P$ to
$\GL_3(\F)$ by means of a line that $H$ fixes, and count orbits.

The difference between the two families is the element of $H$ over $\rho$. In family (I) it is the translation by $\rho$, and the formula for $\lambda$ is the one of Theorem~\ref{thm:family}. In family (II) it is not a translation. For $q=r=w=0$, for example, family (II) says
\[
\lambda(z;x,y)=(0,\;z/\kappa,\;0),\qquad u\circ u'=\bigl(z+z';\;x+x',\;y+y'+\tfrac1\kappa zx'\bigr).
\]
This is a Heisenberg group with centre $\langle\tau\rangle$ instead of $\langle\rho\rangle$. Over $\GL_3(\F)$ nothing distinguishes the two lines, and so family (II) gives no new orbits for $N=C_p^3$ (Lemma~\ref{lem:line}). But for $N=M_1$ the line $Z$ is the centre of $N$, and family (II) will give additional skew braces.

\subsection{The regular subgroups in \texorpdfstring{$V\rtimes P$}{V x P}}

We write $H(a,b,c,s,t)$ for the subgroups of family (I). They contain $\{[z,1]:z\in Z\}$, and those of family (II) do not.

\begin{proof}[Proof of Theorem~\ref{thm:families}]
Let $H=\{[u,\lambda_u]\}\le V\rtimes P$ be regular.

\emph{The element over $\rho$.} The elements $[u,\lambda_u]$ with $x$-coordinate $0$ form a subgroup of order $p^2$, which is abelian. If
$u=(z;0,y)$ and $v=(z';0,y')$, and $C_u$, $C_v$ are the third entries of $\lambda_u$, $\lambda_v$, then $u\circ v=(z+z'+C_uy';\,0,\,y+y')$. So
$C_uy'=C_vy$. With $u=\rho$ and $v=\tau$ this gives $C_\rho=0$, that is, $\lambda_\rho=(A_0,B_0,0)$.

\emph{The case $B_0=0$.} Put $k=[\rho,(A_0,0,0)]$ and $g=[\sigma,\lambda_\sigma]$. Since $(A_0,0,0)$ is central in $P$, the commutator
$kgk^{-1}g^{-1}$ is a translation, and comparing $kg$ with $gk$ shows that it is $[A_0\rho,1]$. But
$k^{A_0}=[A_0\rho,(A_0^2,0,0)]$ is also in $H$. So $A_0^2=0$, and $[\rho,1]\in H$. From here the proof of Theorem~\ref{thm:family} applies
without change: $\lambda_u$ depends only on $(x,y)$, the quotient of $H$ is given by \eqref{eq:quot}, and $H$ is in family (I).

\emph{The case $B_0\neq0$.} Put $\kappa=1/B_0$ and $r=\kappa A_0$. Since $\lambda_\rho$ fixes $\rho$, a power of $[\rho,\lambda_\rho]$ is
$k=[\kappa\rho,(r,1,0)]$. Multiplying $[\sigma,\lambda_\sigma]$ on the right by a power of $k$, we can make its middle entry $0$. This gives an
element
\[
g_1=[\sigma+q\rho,\,(w,0,c')]\in H .
\]
By \eqref{eq:VPmul}, $kg_1=[(\kappa+q+r;1,1),(r+w,1,c')]$ and $g_1k=[(\kappa+q;1,0),(r+w+c',1,c')]$, so the commutator of $k$ and $g_1$ is
\[
g_2=kg_1k^{-1}g_1^{-1}=[\tau+(r+c')\rho,\,(-c',0,0)].
\]
To check this, multiply $g_2\cdot g_1k$ with \eqref{eq:VPmul}: the first coordinate is $(r+c')+(\kappa+q)-c'$, the first entry is $-c'+(r+w+c')$, and the result is $kg_1$.
Commutators in a group of order $p^3$ are central. The first coordinates of $g_1g_2$ and $g_2g_1$ are $q+r+2c'$ and $q+r$, and $p$ is odd, so
$c'=0$. So $g_1=[\sigma+q\rho,(w,0,0)]$, and by induction $g_1^{\,x}=\bigl[(qx+w\tfrac{x(x-1)}2;\,x,\,0),\,(wx,0,0)\bigr]$. Moreover $g_2^{\,y}=[(ry;0,y),1]$ and $k^j=[(\kappa j;0,0),(rj,j,0)]$. Hence for all $x,y,j$ the subgroup $H$ contains
\[
g_2^{\,y}g_1^{\,x}k^{j}=\Bigl[\bigl(\kappa j+ry+qx+w\tfrac{x(x-1)}2;\,x,\,y\bigr),\;(wx+rj,\;j,\;0)\Bigr].
\]
These are the $p^3$ elements in (II), so $H$ is in family (II). \lean{exists_fam_of_isRegular}

\emph{Every member of the list is regular.} Each set has exactly one element $[u,\,\cdot\,]$ for each $u\in V$, so it is enough to show
$\lambda_u\lambda_v=\lambda_{u\circ v}$. For (I) this was done in the proof of Theorem~\ref{thm:family}. For (II), let $j$ and $j'$ belong to
$u=(z;x,y)$ and $v=(z';x',y')$. Then $u\circ v=(z+z'+(wx+rj)x';\,x+x',\,y+y'+jx')$, and the value $j''$ of $u\circ v$ satisfies
\[
\kappa j''=\kappa j+\kappa j'+(wx+rj)x'-rjx'-wxx'=\kappa(j+j').
\]
By \eqref{eq:mul}, this is what we need. \lean{famOne_isRegular,famTwo_isRegular}

\emph{No repetitions.} In (I), $\lambda_\rho=1$, and $\lambda_\sigma=(a,b,c)$ and $\lambda_\tau=(s,0,t)$ give the parameters. In (II),
$\lambda_\rho=(r/\kappa,1/\kappa,0)\neq1$ gives $\kappa$ and $r$, and then $\lambda_\sigma=(w+rj,j,0)$ with $j=-q/\kappa$ gives $q$ and $w$.
\lean{famOne_injective,famTwo_injective,famOne_ne_famTwo}
\end{proof}

\begin{proposition}\label{prop:elemtypes}
Let $p>3$. Every regular subgroup of $\Hol(V)$ is isomorphic to $C_p^3$ or to $M_1$. The group $H(a,b,c,s,t)$ is isomorphic to $C_p^3$ if $c=s$, and
to $M_1$ if $c\neq s$. The groups in family \textup{(II)} are isomorphic to $M_1$.
\lean{mulEquiv_CpCubed_or_M1_of_isRegular,famOne_iso_iff,famTwo_iso_M1}
\end{proposition}
\begin{proof}
An element $h\in V\rtimes P$ is an affine map of $V$, and so a unipotent $4\times4$ matrix. Hence $(h-1)^4=0$, and
$h^p-1=(h-1)^p=0$ because $p>3$. By Lemma~\ref{lem:sylow}, every regular subgroup therefore has exponent $p$. It has order $p^3$, so it is
$C_p^3$ if it is abelian, and $M_1$ if not.

In family (I), $H$ is generated by $[\rho,1]$, which is central, and by $g=[\sigma,(a,b,c)]$ and $h=[\tau,(s,0,t)]$. The automorphism parts of $gh$ and $hg$
are equal, and their translation parts are $\sigma+\tau+c\rho$ and $\sigma+\tau+s\rho$. So $H$ is abelian exactly when $c=s$. In family (II), the
commutator $g_2$ above is not trivial.
\end{proof}

In particular $\et(G,C_p^3)=e(G,C_p^3)=0$ if $G$ is neither $C_p^3$ nor $M_1$. As in Section~\ref{sec:mixed}, this is the only place where $p=3$ must be excluded.

\subsection{Fixed lines}
By a \emph{line} we mean a subgroup $L\le V$ of order $p$. We say that a regular subgroup $H$ \emph{fixes} $L$ if $[l,1]\in H$ and $\alpha(l)=l$ for all $l\in L$ and all
$[v,\alpha]\in H$. Since $[v,\alpha][l,1]=[v+\alpha(l),\alpha]$ and $[l,1][v,\alpha]=[l+v,\alpha]$, this means that
$\{[l,1]:l\in L\}$ is contained in the centre of $H$. If $H$ fixes $L$ and $\alpha\in\GL_3(\F)$, then the conjugate of $H$ by $\alpha$ fixes $\alpha(L)$.

\begin{lemma}\label{lem:line}
Let $p$ be odd, and let $H$ be a regular subgroup of $\Hol(V)$.
\begin{enumerate}[label=\textup{(\roman*)}]
\item $H$ fixes a line. If $H$ is not abelian, this line is unique.
\item $H$ is conjugate under $\GL_3(\F)$ to a member of family \textup{(I)}.
\item If $c\neq s$ or $at-cs\neq0$, then $Z$ is the only line that $H(a,b,c,s,t)$ fixes.
\end{enumerate}
\lean{exists_fixesLine,exists_autConj_famOne,eq_lineZ_of_fixesLine}
\end{lemma}
\begin{proof}
(i) By Lemma~\ref{lem:sylow} we may assume that $H\le V\rtimes P$. Family (I) fixes $Z$. In family (II), $H$ contains $[\tau+r\rho,1]$, and every
$\lambda_u$ has third entry $0$, so it fixes $\rho$ and $\tau$. Hence $H$ fixes $\langle\tau+r\rho\rangle$. If $H$ is not abelian, its
centre has order $p$, so there is only one such line.

(ii) By (i) we may assume that $H$ fixes $Z$. Then $H$ acts on $V/Z$ as a $p$-group, so it fixes a non-zero vector of $V/Z$. An element of
$\GL_3(\F)$ that fixes $\rho$ moves this vector to the class of $\tau$. After this conjugation, every $\lambda_u$ fixes $\rho$ and the class of $\tau$,
and it has $p$-power order, so it is in $P$. Thus $H\le V\rtimes P$, and since $[\rho,1]\in H$, it is in family (I).

(iii) If $c\neq s$, use (i). Let $c=s$ and $at-c^2\neq0$. If $H$ fixes the line spanned by $(z;x,y)$, then $\lambda(x,y)=1$, so $ax+cy=0$ and
$cx+ty=0$. Hence $x=y=0$.
\end{proof}

\begin{lemma}\label{lem:linecount}
Let $p>3$ and let $L$ be a line. The number of regular subgroups that fix $L$ is $(p^2+p-1)p^2$ for the type $C_p^3$, and
$(p-1)(p^2+p-1)p^2$ for the type $M_1$. \lean{card_regular_fixesLine}
\end{lemma}
\begin{proof}
All lines are conjugate under $\GL_3(\F)$, so we may take $L=Z$. Let $H$ fix $Z$, and consider the action of $H$ on $V/Z$.

If this action is trivial, then $H\le V\rtimes P$, and $H$ is in family (I) with $b=0$. There are $p^4$ such subgroups, and $p^3$ of them
have $c=s$.

Otherwise the image of $H$ in $\GL_2(\F)$ has order $p$, and it fixes exactly one of the $p+1$ lines of $V/Z$. The stabiliser of
$Z$ in $\GL_3(\F)$ permutes these lines transitively, so each of them occurs equally often. For the line spanned by $\tau$ we get the
members of family (I) with $b\neq0$ and $t=0$. There are $(p-1)p^3$ of them, and $(p-1)p^2$ have $c=s$.

By Proposition~\ref{prop:elemtypes} the two numbers are
\begin{align*}
p^3+(p+1)(p-1)p^2&=(p^2+p-1)p^2,\\
(p-1)p^3+(p+1)(p-1)^2p^2&=(p-1)(p^2+p-1)p^2. \qedhere
\end{align*}
\end{proof}

\begin{proposition}\label{prop:elemeprime}
Let $p>3$. Then
\[
e'(M_1,C_p^3)=(p^3-1)(p^2+p-1)p^2,\qquad e'(C_p^3,C_p^3)=(p^4+p^3-1)p^2 .
\]
\lean{ePrime_M1_CpCubed,ePrime_CpCubed_CpCubed}
\end{proposition}
\begin{proof}
There are $p^2+p+1$ lines, and $(p^2+p+1)(p-1)=p^3-1$. A subgroup of type $M_1$ fixes exactly one line, so the first formula follows
from Lemma~\ref{lem:linecount}.

Now let $H$ be abelian, and put $T=\{v\in V:[v,1]\in H\}$. Then $H$ fixes exactly the lines in $T$, and $T\neq0$. We count the pairs $(H,L)$ where $H$ fixes $L$. By
Lemma~\ref{lem:linecount} there are $(p^2+p+1)(p^2+p-1)p^2$ of them. A subgroup $H$ is counted once if $|T|=p$.
\begin{itemize}
\item If $|T|=p^3$, then $H=\{[v,1]:v\in V\}$, and it is counted $p^2+p+1$ times.
\item If $|T|=p^2$, then $H$ is counted $p+1$ times. We show that there are $(p^2+p+1)(p^2-1)$ such subgroups. Fix the plane $T$ and a linear form
$\ell$ with kernel $T$. Since $H$ is abelian, $\lambda_u$ fixes $T$ pointwise and depends only on $\ell(u)$. It has $p$-power order, and $\Aut(V/T)$ has order $p-1$, so it is the identity on $V/T$. So
$\lambda_u(v)-v$ lies in $T$, and it is a multiple of $\ell(v)$. As $\lambda$ is a homomorphism on $V/T$, we get
\begin{equation}\label{eq:plane}
\lambda_u(v)=v+\ell(u)\ell(v)\,t_0\qquad\text{for some } t_0\in T,\ t_0\neq0 .
\end{equation}
Conversely, $\ell(t_0)=0$ gives $\ell(u\circ v)=\ell(u)+\ell(v)$, so each $t_0$ defines a regular subgroup. It is abelian because
$u\circ v=u+v+\ell(u)\ell(v)\,t_0$ is symmetric. There are $p^2+p+1$ planes and $p^2-1$ choices of $t_0$.
\end{itemize}
So the number of pairs exceeds the number of subgroups by $(p^2+p)+p(p^2+p+1)(p^2-1)$, and
\[
e'(C_p^3,C_p^3)=(p^2+p+1)\bigl((p^2+p-1)p^2-p(p^2-1)\bigr)-(p^2+p)=(p^4+p^3-1)p^2 . \qedhere
\]
\end{proof}

By the table in Section~\ref{sec:prelim}, $|\Aut(C_p^3)|=(p^3-1)\,|\Aut(M_1)|$. With Theorem~\ref{thm:byott} this proves the statements about $e$ in
Theorem~\ref{thm:elem}.

\subsection{Counting the orbits}
By Lemma~\ref{lem:line}(ii) it is enough to decide which members of family (I) are conjugate. An element of $\GL_3(\F)$ that maps $Z$ to itself has the form
\begin{equation}\label{eq:stab}
\alpha:(z;v)\mapsto(ez+f_1x+f_2y;\,Xv),\qquad v=\begin{pmatrix}x\\y\end{pmatrix},\quad e\in\F^\times,\ f_1,f_2\in\F,\ X\in\GL_2(\F).
\end{equation}

\begin{lemma}\label{lem:elemconj}
Let $\alpha$ be as in \eqref{eq:stab}, and suppose that conjugation by $\alpha$ sends $H(a,b,c,s,t)$ to $H(a',b',c',s',t')$. Then $b=0$ if and only if $b'=0$.
\begin{enumerate}[label=\textup{(\roman*)}]
\item If $b=0$, put $D=\begin{pmatrix}a&c\\s&t\end{pmatrix}$, and define $D'$ in the same way. Then $D'=e\,X^{-\mathsf T}DX^{-1}$. In particular
\[
c'-s'=\frac{e}{\det X}\,(c-s),\qquad \det D'=\frac{e^2}{(\det X)^2}\det D .
\]
\item If $b\neq0$, then $X=\begin{pmatrix}l&0\\m&n\end{pmatrix}$ for some $l,m,n$, and $t=t'=0$. Moreover
\begin{gather*}
b'=\frac{bn}{l^2},\qquad c'=\frac{e}{ln}\,c,\qquad s'=\frac{e}{ln}\,s,\\
a'=\frac e{l^2}\Bigl(a-\frac{(c+s)m}n+\frac{b(c-s)}2\Bigl(\frac1l-1\Bigr)\Bigr)+\frac{f_2b}{l^2}.
\end{gather*}
\end{enumerate}
Conversely, for $b=0$ every $\alpha$ in \eqref{eq:stab}, and for $b\neq0$ every such $\alpha$ with lower triangular $X$, sends $H(a,b,c,s,t)$ to
the member of family \textup{(I)} given by these formulas.
\lean{famOne_map_iff_formMat,famOne_map_lower}
\end{lemma}
\begin{proof}
We have $b=0$ exactly when $H$ acts trivially on $V/Z$, and this does not change. As in Proposition~\ref{prop:conj},
$\lambda'(\alpha(u))=\alpha\lambda(u)\alpha^{-1}$.

We first show that the conjugates in the last statement belong to family (I). They contain the translations by $Z$, because $\alpha$ maps $Z$ to itself. If $b=0$, the conjugate acts trivially on $V/Z$. If $b\neq0$ and $X$ is lower triangular, it acts on $V/Z$ by lower unitriangular matrices, because $X$ normalises the group of these matrices. Its linear parts also fix every element of $Z$, because those of $H$ do. So in both cases the conjugate lies in $V\rtimes P$. It contains $[\rho,1]$, and the members of family (II) do not. So it is in family (I) by Theorem~\ref{thm:families}.

(i) If $b=0$, then $\lambda_u(v)=v+(u^{\mathsf T}Dv)\rho$, where $u$ and $v$ also denote the classes in $\F^2$. So
$\lambda'_{Xu}(Xv)=Xv+e\,(u^{\mathsf T}Dv)\rho$.

(ii) If $b\neq0$, the only line of $V/Z$ fixed by $H$ is spanned by $\tau$. The same holds for the conjugate, so $X$ is lower triangular. Now
\[
\alpha\,(A,B,C)\,\alpha^{-1}=\Bigl(\frac el\,A-\frac{em}{ln}\,C+\frac{f_2}l\,B,\;\;\frac nl\,B,\;\;\frac en\,C\Bigr),
\]
and the points $\bigl(\frac1l,-\frac m{ln}\bigr)$ and $\bigl(0,\frac1n\bigr)$ of $V/Z$ go to $(1,0)$ and $(0,1)$. Evaluate $\lambda$ at these
points.
\end{proof}

\begin{theorem}\label{thm:elemorbits}
Let $p>3$. Table~\ref{tab:elemorbits} lists representatives for the $\GL_3(\F)$-orbits on the regular subgroups of $\Hol(V)$, without repetition. There
are $5$ orbits of type $C_p^3$ and $2p+1$ orbits of type $M_1$.
\lean{eTilde_CpCubed_CpCubed,card_famOneOrbits_of_ne,eTilde_M1_CpCubed}
\notlean{the list of representatives as a separate statement, as in Theorem~\ref{thm:orbits}}
\end{theorem}

\begin{table}[ht]
\centering\small
\begin{tabular}{lllll}
\toprule
Type & Case & Invariant & Representatives $(a,b,c,s,t)$ & Orbits\\
\midrule
$C_p^3$ & $|T|=p^3$ & & $(0,0,0,0,0)$ & $1$\\
$(c=s)$ & $|T|=p^2$ & & $(1,0,0,0,0)$ & $1$\\
 & $|T|=p$, $b=0$ & class of $\det D$ & $(1,0,0,0,\varepsilon)$, $\;\varepsilon\in\{1,\nu\}$ & $2$\\
 & $|T|=p$, $b\neq0$ & & $(0,1,1,1,0)$ & $1$\\
\midrule
$M_1$ & $b=0$, $D$ not alternating & $\det D/d^2$ & $(1,0,1,0,w)$, $\;w\in\F$ & $p$\\
$(c\neq s)$ & $b=0$, $D$ alternating & & $(0,0,\frac12,-\frac12,0)$ & $1$\\
 & $b\neq0$ & ratio $[c:s]$ & $(0,1,1,w,0)$, $\;w\neq1$, and $(0,1,0,1,0)$ & $p$\\
\bottomrule
\end{tabular}
\caption{Orbits of regular subgroups of $\Hol(C_p^3)$. Here $d=c-s$, $T=\{v:[v,1]\in H\}$ and $\nu$ is a fixed non-square. The matrix $D$ is alternating if $a=t=c+s=0$.}
\label{tab:elemorbits}
\end{table}

\begin{proof}
\emph{A normal form for $D$.} Let $b=0$, and suppose that $D$ is not alternating. Then $\varepsilon=v^{\mathsf T}Dv\neq0$ for some $v\in\F^2$. Choose $w\neq0$ with
$w^{\mathsf T}Dv=0$. Then $w\notin\langle v\rangle$, and we may scale $w$ so that the matrix $(v\,|\,w)$ has determinant $\varepsilon$. Take
$X^{-1}=(v\,|\,w)$ and $e=\varepsilon^{-1}=\det X$. By Lemma~\ref{lem:elemconj}, $c-s$ and $\det D$ do not change, so
\begin{equation}\label{eq:normal}
D'=\begin{pmatrix}1&c-s\\0&\det D\end{pmatrix}.
\end{equation}

\emph{Type $M_1$.} Let $c\neq s$. By Lemma~\ref{lem:line}(iii), $Z$ is the only line that $H$ fixes. So an automorphism that conjugates one such member of
family (I) to another maps $Z$ to itself, and Lemma~\ref{lem:elemconj} applies.
\begin{itemize}
\item If $b=0$, the quotient $\det D/d^2$ is invariant, and so is whether $D$ is alternating. Choose $e$ to make $d=1$. If $D$ is alternating, then
$(c,s)=(\frac12,-\frac12)$. If not, \eqref{eq:normal} gives $(1,0,1,0,\det D)$.
\item If $b\neq0$, the ratio $[c:s]$ is invariant. Take $l=1$ and $m=0$. Then $n$ makes $b'=1$, $e$ scales $(c,s)$ by any non-zero factor, and $f_2$ makes $a'=0$. There are
$p+1$ ratios, and $[1:1]$ is excluded.
\end{itemize}

\emph{Type $C_p^3$.} Let $c=s$. The order of $T$ is invariant.
\begin{itemize}
\item If $|T|=p^3$, there is only one subgroup.
\item If $|T|=p^2$, then $H$ is given by \eqref{eq:plane}. The group $\GL_3(\F)$ is transitive on the pairs $(\ell,t_0)$ with $\ell\neq0$, $t_0\neq0$ and
$\ell(t_0)=0$, so there is one orbit.
\item If $|T|=p$, then $T=Z$ is the only line that $H$ fixes, and again Lemma~\ref{lem:elemconj} applies. Let $b=0$. Then $\det D\neq0$, and by
Lemma~\ref{lem:elemconj} its class is invariant. By \eqref{eq:normal} we may take $D=\operatorname{diag}(1,\Delta)$, and $e=1$ and
$X^{-1}=\operatorname{diag}(1,\mu)$ change $\Delta$ to $\mu^2\Delta$. So there are two orbits. Let $b\neq0$. Then $t=0$, and
$|T|=p$ gives $c\neq0$. As above we can make $b=1$, $c=s=1$ and $a=0$, so there is one orbit.
\end{itemize}
Adding the last column gives $1+1+2+1=5$ and $p+1+p=2p+1$.
\end{proof}

This completes the proof of Theorem~\ref{thm:elem}.

\section{Additive group \texorpdfstring{$M_1$}{M1}}\label{sec:M1}

\begin{theorem}[{\cite{NZ19}}]\label{thm:M1}
Let $p>3$. Then
\begin{align*}
\et(C_p^3,M_1)&=2p+1, & e(C_p^3,M_1)&=(p^3-1)(p^2+p-1)p^2,\\
\et(M_1,M_1)&=2p^2-p+3, & e(M_1,M_1)&=(2p^3-3p+1)p^2,
\end{align*}
and $\et(G,M_1)=e(G,M_1)=0$ for every other group $G$.
\lean{eTilde_CpCubed_M1,eTilde_M1_M1,hgs_CpCubed_M1,hgs_M1_M1,eTilde_eq_zero_M1,hgsCount_eq_zero_M1}
\end{theorem}

As in Section~\ref{sec:M2}, we put $M_1$ and $C_p^3$ on the same set and use Lemma~\ref{lem:transport}. This leads back to the two families of Theorem~\ref{thm:families}. The new point is that the line $Z$ is now special, because it is the centre of the additive group. Let $K$ be the group of the linear maps that come from automorphisms of $M_1$. We have to distinguish the regular subgroups that fix $Z$, and so contain the translations by $Z$, from the others. The first are
the $K$-conjugates of family (I), and the others are the $K$-conjugates of family (II).

\subsection{The classification}
We keep the notation of Section~\ref{sec:elem}, and let $M_1$ be the group $(V,*)$ of Lemma~\ref{lem:transport}, that is,
\[
v*v'=v+v'+\tfrac12(yx'-xy')\,\rho .
\]
A linear map \eqref{eq:stab} multiplies $\rho$ by $e$, and it has determinant $\det X$ on $V/Z$. So $K=\Aut(M_1)$ is the group of the maps \eqref{eq:stab} with $e=\det X$. It contains $P$, because the elements of $P$ have $e=\det X=1$.
\lean{mem_autM1Lin,triAut_mem_autM1Lin,card_mulAut_M1}

\begin{proposition}\label{prop:M1transport}
Let $p$ be odd. The regular subgroups of $\Hol(M_1)$ are the regular subgroups of $\Hol(V)$ that lie in $V\rtimes K$. Two of them are conjugate under $\Aut(M_1)$ exactly when they are conjugate under $K$.
\lean{exists_regSub_M1_equiv}
\end{proposition}
\begin{proof}
This is Lemma~\ref{lem:transport}(ii) and (iii). In contrast to Proposition~\ref{prop:M2transport}, not every regular subgroup of $\Hol(V)$ lies in $V\rtimes K$, because $P$ is not normal in $\GL_3(\F)$.
\end{proof}

\begin{proposition}\label{prop:M1fam}
Let $p$ be odd.
\begin{enumerate}[label=\textup{(\roman*)}]
\item Every regular subgroup of $\Hol(V)$ that fixes $Z$ is contained in $V\rtimes K$.
\item Every regular subgroup of $V\rtimes K$ is conjugate under $K$ to a member of family \textup{(I)} or \textup{(II)}. It fixes $Z$ exactly when that
member is in family \textup{(I)}.
\end{enumerate}
\lean{le_holSubgroup_autM1Lin,exists_autM1Lin_map_eq_fam,map_lineZ_of_mem_autM1Lin,famTwo_not_fixesZ,fixesLine_lineZ_famOne}
\end{proposition}
\begin{proof}
(i) Let $H$ be regular and fix $Z$, and let $[v,\alpha]\in H$. Then $\alpha$ fixes $\rho$, so it has the form \eqref{eq:stab} with $e=1$. Its determinant
$\det X$ has $p$-power order in $\F^\times$, so $\det X=1=e$.

(ii) The group $P$ is a Sylow $p$-subgroup of $\GL_3(\F)$, and so of $K$. By Sylow's theorem in $K$, a regular subgroup of $V\rtimes K$ is conjugate under $K$ to a
subgroup of $V\rtimes P$, and Theorem~\ref{thm:families} applies. The group $K$ maps $Z$ to itself. Family (I) fixes $Z$, and family (II) does not contain
$[\rho,1]$.
\end{proof}

\begin{proposition}\label{prop:M1eprime}
Let $p>3$. Then
\[
e'(C_p^3,M_1)=(p^2+p-1)p^2,\qquad e'(M_1,M_1)=(2p^3-3p+1)p^2,
\]
and $e'(G,M_1)=0$ for every other $G$. \lean{ePrime_CpCubed_M1,ePrime_M1_M1}
\end{proposition}
\begin{proof}
By Proposition~\ref{prop:elemtypes} only the types $C_p^3$ and $M_1$ occur. By Proposition~\ref{prop:M1transport} we count regular subgroups $H$ of $V\rtimes K$.
Those that fix $Z$ are counted in Lemma~\ref{lem:linecount}.

The others are conjugate under $K$ to members of family (II), so they have type $M_1$. For such a member the entry $j$ in Theorem~\ref{thm:families} is not
always $0$. So the image of $H$ in $\GL_2(\F)$ has order $p$, and it fixes exactly one of the $p+1$ lines of $V/Z$. We have $H\le V\rtimes P$ exactly when this line is
spanned by $\tau$: if $H$ fixes this line, then the matrices $X$ in \eqref{eq:stab} are triangular and have $p$-power order, so their diagonal entries are $1$, and $e=\det X=1$. In this case $H$ is one of the $(p-1)p^3$ members of family (II). Since $K$ permutes the $p+1$ lines transitively, there are $(p+1)(p-1)p^3$ subgroups
that do not fix $Z$. Hence
\[
e'(M_1,M_1)=(p-1)(p^2+p-1)p^2+(p^2-1)p^3=(2p^3-3p+1)p^2 . \qedhere
\]
\end{proof}

Since $|\Aut(C_p^3)|=(p^3-1)\,|\Aut(M_1)|$, Theorem~\ref{thm:byott} gives the statements about $e$ in Theorem~\ref{thm:M1}, and $\et(G,M_1)=0$ for every
other $G$.

\subsection{Counting the orbits}
By Proposition~\ref{prop:M1fam}, every orbit of $K$ contains a member of family (I) or (II), and not of both.

\begin{proposition}\label{prop:M1one}
Under $K$, family \textup{(I)} has $2p+1$ classes with $c=s$ and $(p-1)(2p+1)$ classes with $c\neq s$.
\lean{card_famOneOrbitsA_of_eq,card_famOneOrbitsA_of_ne}
\end{proposition}
\begin{proof}
We argue as for Proposition~\ref{prop:M2orbits}. Put $\delta=c-s$. By Lemma~\ref{lem:elemconj}, a map \eqref{eq:stab} multiplies $\delta$ by $e/\det X$. So the maps in $K$ do not change $\delta$. By the proof of Theorem~\ref{thm:elemorbits}, the members of family (I) with $\delta\neq0$ form $2p+1$ classes under the maps \eqref{eq:stab}.

Let $d\neq0$. Each of these classes contains a member with $\delta=d$: take $X=1$, $f_1=f_2=0$ and a suitable $e$. If a map \eqref{eq:stab} takes one member with $\delta=d$ to another, then $e=\det X$, so it is in $K$. Hence there are $2p+1$ classes under $K$ with $\delta=d$.

For $d=0$ we use $\tau_1$ again, with $\rho$ in place of $pe_1$. As in Section~\ref{sec:M2}, every $\lambda_u$ in family (I) is the identity on $Z$, has determinant $1$ on $V/Z$, and depends only on the class of $u$. So $\tau_d(H)$ is a regular subgroup. It lies in $V\rtimes P$ and contains $[\rho,1]$, so it is in family (I), with the parameters \eqref{eq:twist}. The elements of $K$ preserve $+$ and $(u,v)\mapsto\omega(u,v)\rho$, so $\tau_d$ commutes with conjugation by $K$. \lean{famOneConjA_twistParam} Hence there are as many classes with $\delta=0$ as with $\delta=1$.
\end{proof}

\begin{proposition}\label{prop:M1two}
Under $K$, family \textup{(II)} has $4$ classes. They are given by the class of $\kappa$ in $\F^\times/(\F^\times)^2$ and by whether $w=0$.
\lean{card_famTwoOrbitsA}
\notlean{the description of the classes as a separate statement. It is used in the proof of the number $4$}
\end{proposition}
\begin{proof}
Suppose that $\alpha\in K$ sends a member $H$ of family (II) to another. Both fix only the line of $V/Z$ spanned by $\tau$, so $\alpha$ is given by
\eqref{eq:stab} with $X=\begin{pmatrix}l&0\\m&n\end{pmatrix}$ and $e=ln$. Conversely, we show that every such $\alpha$ sends the member with parameters
$(\kappa,r,q,w)$ to the one with parameters
\begin{equation}\label{eq:famtwoconj}
\begin{gathered}
\kappa'=l^2\kappa,\qquad w'=\frac{nw}l,\qquad r'=lr+\frac{f_2}n,\\
q'=nq+\frac{f_1}l-\frac{mr'}l-\frac{nw}{2l}(l-1).
\end{gathered}
\end{equation}
The elements of $H$ are given by
\[
z=ry+qx+w\tfrac{x(x-1)}2+\kappa j,\qquad\lambda=(wx+rj,\;j,\;0).
\]
As in the proof of Lemma~\ref{lem:elemconj}, $\alpha\,(A,B,0)\,\alpha^{-1}=\bigl(nA+\frac{f_2}lB,\,\frac nlB,\,0\bigr)$. So $j'=\frac{nj}l$, and since $x'=lx$, the
new first entry is $nwx+\bigl(nr+\frac{f_2}l\bigr)j=w'x'+r'j'$. The point $(z;x,y)$ goes to $z'=lnz+f_1x+f_2y$, $x'=lx$, $y'=mx+ny$. We substitute and compare with
$z'=r'y'+q'x'+w'\frac{x'(x'-1)}2+\kappa'j'$. The coefficients of $j$ give $\kappa'$, and those of $y$ agree. For the terms in $x$ we use
\[
lnw\,\tfrac{x(x-1)}2-\tfrac{nw}l\,\tfrac{lx(lx-1)}2=-\tfrac12nw(l-1)\,x ,
\]
and get $q'$. \lean{famTwo_map_lower}

So the class of $\kappa$ and the condition $w=0$ are invariants. Conversely, choose $l$ to make $\kappa$ one of two fixed representatives, then $n$ to make $w$ equal to $0$ or $1$,
then $f_2$ to make $r=0$ and $f_1$ to make $q=0$.
\end{proof}

\begin{proof}[Proof of Theorem~\ref{thm:M1}]
It remains to find $\et$. By Proposition~\ref{prop:elemtypes}, a member of family (I) has type $C_p^3$ if $c=s$ and $M_1$ if $c\neq s$, and family (II) has type $M_1$. So
Propositions~\ref{prop:M1transport}, \ref{prop:M1one} and~\ref{prop:M1two} give $\et(C_p^3,M_1)=2p+1$ and
$\et(M_1,M_1)=(p-1)(2p+1)+4=2p^2-p+3$.
\end{proof}

\section{The symmetry of the tables}\label{sec:duality}

We prove Theorem~\ref{thm:duality}, derive the formula for $e$ from it, and show where the symmetry stops. Section~\ref{sec:pairs} describes which groups are exchanged, and Section~\ref{sec:coh} explains the same in the language of cohomology. A reader who wants only the proof needs Lemmas~\ref{lem:twist} and~\ref{lem:Zann} and Proposition~\ref{prop:form}: we can change the addition by a form, the form lives on a quotient of order $p^2$, and exactly one form exchanges the two groups.

\subsection{Pairs of groups}\label{sec:pairs}
\notlean{this subsection is an explanation, and no formal proof uses it}

We first explain which groups are exchanged. Let $p$ be odd, and let $E$ be a non-cyclic group of order $p^3$, written additively. It has a central subgroup $Z$ of order $p$ with $E/Z\cong C_p^2$. Two maps describe $E$: the power map $\pi:E/Z\to Z$, which sends the class of $x$ to $px$, and the commutator
$c:E/Z\times E/Z\to Z$. The first is linear, because $p(x+y)$ and $px+py$ differ by $\pm\binom p2c(x,y)=0$, and the second is an alternating form. Whether they are zero determines the group:
\begin{center}
\begin{tabular}{lll}
\toprule
 & $c=0$ (abelian) & $c\neq0$ (non-abelian)\\
\midrule
$\pi=0$ (exponent $p$) & $C_p^3$ & $M_1$\\
$\pi\neq0$ (exponent $p^2$) & $\Cpp$ & $M_2$\\
\bottomrule
\end{tabular}
\end{center}
So each row consists of a non-abelian group and its abelian version, in which the commutator is removed and the power map is kept. A skew brace consists of two groups on one set. Let $p>3$, and suppose that the two groups are not cyclic. By Proposition~\ref{prop:orders} they lie in the same row. If they are different, one is abelian and one is not.
The duality keeps the row and exchanges the two columns: it makes the non-abelian operation abelian, and the abelian one non-abelian. The method is to keep the maps $\lambda_a$ of the skew brace and to change its addition by an alternating form.

\subsection{The cohomology behind the pairs}\label{sec:coh}
\notlean{this subsection is an explanation, and no formal proof uses it}

This subsection is for orientation. It assumes no knowledge of cohomology, and the proofs below do not use it. All coefficients are in $\F$, with trivial action.

\emph{Extensions and cocycles.} Let $Q$ be a finite group, written multiplicatively. We want to describe all groups $E$ with a central subgroup $\F$ and $E/\F\cong Q$. If we choose a representative in $E$ for each element of $Q$, then every element of $E$ is a pair $(z,q)$ with $z\in\F$ and $q\in Q$, and
\[
(z,q)(z',q')=\bigl(z+z'+f(q,q'),\;qq'\bigr)
\]
for some function $f:Q\times Q\to\F$. The product is associative exactly when
\[
f(q,q')+f(qq',q'')=f(q',q'')+f(q,q'q'').
\]
Such a function is called a \emph{cocycle}. Other representatives, which differ by a function $h:Q\to\F$, change $f$ by $h(q)+h(q')-h(qq')$. A function of this form is called a \emph{coboundary}.

\emph{The groups $H^1$ and $H^2$.} The sum of two cocycles is a cocycle, and the sum of two coboundaries is a coboundary. So we can form the quotient
\[
H^2(Q,\F)=\{\text{cocycles}\}/\{\text{coboundaries}\}.
\]
This is why it is a group, and even a vector space over $\F$. Its elements are the central extensions of $Q$ by $\F$, and its zero element is the direct product $\F\times Q$. In the same way $H^1(Q,\F)$ is the group of homomorphisms $Q\to\F$. Its dimension is the smallest number of generators of $Q$, if $Q$ is a $p$-group.

\emph{The case that we need.} Let $Q=C_p^2=\F^2$, now written additively, with $p$ odd. The maps $\pi$ and $c$ of Section~\ref{sec:pairs} can be computed from a cocycle:
\[
\pi(q)=\sum_{i=0}^{p-1}f(iq,q),\qquad c(q,q')=f(q,q')-f(q',q).
\]
Both are $0$ for a coboundary, and both are additive in $f$. So $f\mapsto(\pi,c)$ is a homomorphism from $H^2(C_p^2,\F)$ to the pairs of a linear map and an alternating form. It is an isomorphism:
\begin{itemize}
\item If $\pi=0$ and $c=0$, then $E$ is elementary abelian. So the subgroup $\F$ has a complement, $E$ is the direct product, and the class of $f$ is $0$.
\item For $q=(x,y)$, $q'=(x',y')$, the cocycle $f=yx'$ has $\pi=0$ and $c\neq0$. The cocycle that is $1$ if there is a carry in the addition $x+x'$ modulo $p$, and $0$ if not, has $c=0$ and $\pi(q)=x$. The carry in $y+y'$ gives $\pi(q)=y$.
\end{itemize}
So $H^2(C_p^2,\F)$ has dimension $3$: two dimensions for $\pi$ and one for $c$. Different classes can give isomorphic groups. Among the $p^3$ classes, $1$ gives $C_p^3$, $p-1$ give $M_1$, $p^2-1$ give $\Cpp$, and $(p^2-1)(p-1)$ give $M_2$.

\emph{Which of these groups are trivial?} For a $p$-group $Q\neq1$, neither $H^1(Q,\F)$ nor $H^2(Q,\F)$ is ever zero. What can be zero is the part of $H^2$ that comes from commutators. It is measured by the \emph{Schur multiplier} $H_2(Q,\mathbb Z)$, a finite abelian group with
\[
\dim H^2(Q,\F)=\dim H^1(Q,\F)+\operatorname{rank}H_2(Q,\mathbb Z)
\]
for a $p$-group $Q$, where the rank is the smallest number of generators. For $p$ odd the values for the groups of order $p^2$ and $p^3$ are known, see \cite{Kar87}; for $p=3$ and $p=5$ we also checked them with GAP:
\begin{center}
\begin{tabular}{lcccl}
\toprule
$Q$ & $\dim H^1(Q,\F)$ & $\dim H^2(Q,\F)$ & $H_2(Q,\mathbb Z)$ & \\
\midrule
$C_{p^2}$, $C_{p^3}$ & $1$ & $1$ & $0$ & only a power map\\
$C_p^2$ & $2$ & $3$ & $C_p$ & one commutator form\\
\addlinespace
$\Cpp$ & $2$ & $3$ & $C_p$ & one commutator form\\
$C_p^3$ & $3$ & $6$ & $C_p^3$ & three independent commutator forms\\
$M_1$ & $2$ & $4$ & $C_p^2$ & \\
$M_2$ & $2$ & $2$ & $0$ & \\
\bottomrule
\end{tabular}
\end{center}
The remarks in the last column are for abelian $Q$. In that case the commutator of an extension is an alternating form $Q\times Q\to\F$, and these forms are a vector space whose dimension is the rank of $H_2(Q,\mathbb Z)$.

\emph{How this helps.} For order $p^3$ we need only the row of $C_p^2$; the rows for groups of order $p^3$ matter for extensions of order $p^4$.
\begin{itemize}
\item If $Q$ is cyclic, then every alternating form on $Q$ is $0$, and there is nothing that we could add. This fits with the fact that $C_{p^3}$ has no partner in the tables.
\item For $Q=C_p^2$ the alternating forms have dimension $1$. If we add such a form $\omega$ to the addition of $E$, then $\pi$ does not change, and $c$ becomes $c+2\omega$. So exactly one form makes $E$ abelian. This is the reason for the uniqueness in Proposition~\ref{prop:form}, as far as the addition is concerned. For the second operation there is more to prove, because its cocycle changes by $\omega(a,\lambda_a(b))$ and not by $\omega(a,b)$.
\item For $Q=C_p^3$ the alternating forms have dimension $3$, and the maps $\lambda_a$ need not preserve them. So the argument does not carry over to order $p^4$, and Proposition~\ref{prop:fail} shows that the symmetry can indeed fail there.
\end{itemize}

\subsection{Changing the addition}
Let $B$ be a skew brace, and write $\lambda_a(b)=-a+a\circ b$. Then $\lambda_a\in\Aut(B,+)$ and $\lambda_{a\circ b}=\lambda_a\lambda_b$. The \emph{annihilator} $\Ann(B)$ is the set of all $z$ in the centre of
$(B,+)$ with $\lambda_z=1$ and $\lambda_a(z)=z$ for all $a\in B$. For $z\in\Ann(B)$ and $a\in B$ we have $z\circ a=a\circ z=a+z$. So $\Ann(B)$ is a central subgroup of both groups.

\begin{lemma}\label{lem:twist}
Let $B$ be a finite skew brace and $Z\le\Ann(B)$. Let $\omega:B\times B\to Z$ be additive in each variable, with $\omega(a,a)=0$ for all $a$, with $\omega(a,b)=0$ if $a$ or $b$ is in $Z$, and with
$\omega(\lambda_x(a),\lambda_x(b))=\omega(a,b)$ for all $x$. Put
\[
a\oplus b=a+b+\omega(a,b),\qquad a\odot b=a\oplus\lambda_a(b).
\]
Then $(B,\oplus,\odot)$ is a skew brace with the same maps $\lambda_a$, and $Z$ is contained in its annihilator. \lean{lambdaFun_twist,mem_annihilator_twist}
\end{lemma}
\begin{proof}
The values of $\omega$ are central, and $\omega$ is $0$ on them. So both ways to add $a,b,c$ with $\oplus$ give $a+b+c+\omega(a,b)+\omega(a,c)+\omega(b,c)$. As $\omega(a,0)=\omega(a,-a)=0$, $\oplus$ is a group law, with the same zero and the same negatives, and
every $\lambda_a$ is an automorphism of it, because it is the identity on $Z$ and does not change $\omega$. We have
\begin{equation}\label{eq:odot}
a\odot b=a\circ b+\omega(a,\lambda_a(b)),
\end{equation}
so $a\odot b$ and $a\circ b$ differ by an element of $\Ann(B)$, and $\lambda_{a\odot b}=\lambda_{a\circ b}=\lambda_a\lambda_b$. Hence the elements $[a,\lambda_a]$ form a regular subgroup of
$\Hol(B,\oplus)$, and $(B,\oplus,\odot)$ is a skew brace. By definition its maps are again the $\lambda_a$. As $\omega$ is $0$ if one argument lies in $Z$, the elements of $Z$ are still central for $\oplus$, so $Z$ lies in the annihilator.
\end{proof}

\subsection{Order \texorpdfstring{$p^3$}{p3}}
Let $p>3$, and let $B$ be a skew brace of order $p^3$ whose groups $(B,+)$ and $(B,\circ)$ are not isomorphic. By Proposition~\ref{prop:orders}, the two groups have the same exponent. So they are $C_p^3$ and $M_1$, or $\Cpp$ and $M_2$, in some order, and exactly one of them is abelian. Let $Z$ be the centre of the non-abelian one. It has order $p$, and it is also the commutator subgroup of that group.

\begin{lemma}\label{lem:Zann}
$Z\le\Ann(B)$, and $B/Z$ is elementary abelian of order $p^2$ for both operations.
\lean{annihilator_eq_center}
\notlean{that $B/Z$ is elementary abelian for both operations, as a separate statement. No formal proof uses it}
\end{lemma}
\begin{proof}
Let $(B,+)$ be non-abelian. Every $\lambda_a$ maps its centre $Z$ to itself. As $a\mapsto\lambda_a$ is a homomorphism on a $p$-group and $|Z|=p$, every $\lambda_a$ is the identity on $Z$. For $z\in Z$ and $a\in B$ we have $z\circ a=a\circ z$, because $(B,\circ)$ is abelian. This says $z+\lambda_z(a)=a+z$,
so $\lambda_z=1$.

Let $(B,\circ)$ be non-abelian. Since $\Ann(B)$ lies in its centre $Z$, of order $p$, it is enough to show that $\Ann(B)\neq0$. If $(B,+)\cong\Cpp$, then
$[v,\lambda_v]^p=[pv,1]$ by Lemmas~\ref{lem:sylow} and~\ref{lem:powers}, so $\lambda_{pv}=1$, and as before every $\lambda_a$ is the identity on the subgroup $pB$ of order $p$. So $pB\le\Ann(B)$. If $(B,+)\cong C_p^3$, then by
Lemma~\ref{lem:line}(i) the regular subgroup of $B$ fixes a line, and this means that the line lies in $\Ann(B)$.

As $Z\le\Ann(B)$, both operations and the maps $\lambda_a$ are well defined on $B/Z$. So $C=B/Z$ is a skew brace of order $p^2$. It is elementary abelian for the non-abelian operation of $B$. By Proposition~\ref{prop:orders} with $n=2$, all its elements have the same order for the other operation, so it is elementary abelian for both.
\end{proof}

By a \emph{form} we mean a map $\omega:B/Z\times B/Z\to Z$ that is additive in each variable for $+$ and satisfies $\omega(a,a)=0$. As $B/Z\cong\F^2$ and $Z\cong\F$, the forms are a group of order
$p$. Every $\lambda_x$ is the identity on $Z$, and it acts on $B/Z$ as a matrix of $p$-power order, which has determinant $1$. So $\omega(\lambda_x(a),\lambda_x(b))=\omega(a,b)$. Hence every form satisfies the
hypotheses of Lemma~\ref{lem:twist}. We write $B^\omega$ for the resulting skew brace $(B,\oplus,\odot)$.

\begin{proposition}\label{prop:form}
There is exactly one form $\omega$ such that the non-abelian operation of $B$ becomes abelian in $B^\omega$. It is not $0$, and the other operation becomes non-abelian.
\lean{existsUnique_isDual,TwistForm.IsDual.exchange}
\end{proposition}
\begin{proof}
Let $c(a,b)=a+b-a-b$, and let $k(a,b)$ be the corresponding commutator in $(B,\circ)$. We regard them as maps $B/Z\times B/Z\to Z$. The commutator in $(B,\oplus)$ is $c+2\omega$. By \eqref{eq:odot}, the commutator in $(B,\odot)$ is
$k+k_\omega$, where
\[
k_\omega(a,b)=\omega(a,\lambda_a(b))-\omega(b,\lambda_b(a)).
\]
Modulo $Z$ the operations $\odot$ and $\circ$ agree, and $Z$ is central for both. So both commutators are defined on the same quotient group $(B/Z,\circ)\cong C_p^2$. So $k$ and $k+k_\omega$ are additive in each variable for $\circ$, and they are $0$ if $a=b$. Hence so is $k_\omega$. The maps with these properties also are a
group of order $p$, and $k$ is one of them.

We claim that $k_\omega\neq0$ if $\omega\neq0$. The maps $\lambda_b$ form a $p$-group, and it acts on $B/Z$, which has $p^2$ elements. The orbits have $p$-power length and $\{0\}$ is one of them, so there is
an $a\notin Z$ with $\lambda_b(a)=a$ modulo $Z$ for all $b$. As $\circ$ is commutative modulo $Z$, we have modulo $Z$
\[
a+\lambda_a(b)=a\circ b=b\circ a=b+\lambda_b(a)=b+a ,
\]
so $\lambda_a(b)=b$ modulo $Z$ as well. Thus $k_\omega(a,b)=\omega(a,b)-\omega(b,a)=2\omega(a,b)$, and this is not $0$ for some $b$.

If $(B,+)$ is non-abelian, then $c$ is a form and $k=0$. So $\oplus$ is abelian exactly for $\omega=-\frac12c\neq0$, and then the commutator $k_\omega$ of $\odot$ is not $0$. If $(B,\circ)$ is
non-abelian, then $c=0$ and $k\neq0$. By the claim, $\omega\mapsto k_\omega$ is an injective homomorphism between groups of order $p$, so $k_\omega=-k$ for exactly one $\omega$. It is not $0$, and the commutator $2\omega$ of
$\oplus$ is not $0$.
\end{proof}

For the form $\omega$ in Proposition~\ref{prop:form} we write $\widehat B=B^\omega$ and call it the \emph{dual} of $B$.

\begin{proof}[Proof of Theorem~\ref{thm:duality}]
\emph{The two groups are exchanged.} Let $B$ be a skew brace with $(B,\circ)\cong G$ and $(B,+)\cong N$. By Lemma~\ref{lem:twist}, $\widehat B$ is a skew brace on the same set with the same maps $\lambda_a$. Since $\omega(a,a)=0$, multiples $na$ are the same for $\oplus$ and for $+$. So
$(\widehat B,+)$ has the exponent of $(B,+)$. Exactly one group of $\widehat B$ is abelian, so the two are not isomorphic, and they have the same exponent as well. Therefore all four groups have the same exponent. Of the groups in question, there is one abelian and one non-abelian group with this exponent, so
$(\widehat B,\circ)\cong N$ and $(\widehat B,+)\cong G$.

\emph{The map $B\mapsto\widehat B$ is a bijection.} The subgroup $Z$ is contained in $\Ann(\widehat B)$. So it is also the centre of the non-abelian group of $\widehat B$, and the forms of $\widehat B$ are those of $B$. The form $-\omega$ changes $\widehat B$ back to $B$, where the non-abelian operation
of $\widehat B$ is abelian. By the uniqueness in Proposition~\ref{prop:form}, $\widehat{\widehat B}=B$. An isomorphism $f:B\to C$ of skew braces maps $Z$ and $\omega$ to the subgroup and the form of $C$, again by uniqueness. So $f$ is also an isomorphism
$\widehat B\to\widehat C$. As $\widehat{\widehat B}=B$, the converse holds too. Hence $B\mapsto\widehat B$ is a bijection of isomorphism classes, and $\Aut(\widehat B)=\Aut(B)$.

\emph{The formulas.} For \eqref{eq:sym} we may assume $G\not\cong N$. The first formula is the bijection. For the second, let $H$ be the regular subgroup of $\Hol(N)$ that belongs to $B$. An
automorphism $\alpha$ of $N$ sends $[u,\lambda_u]$ to $[\alpha(u),\alpha\lambda_u\alpha^{-1}]$. So it stabilises $H$ if and only if $\alpha\lambda_u=\lambda_{\alpha(u)}\alpha$ for all $u$, that is, if $\alpha\in\Aut(B)$. Hence the orbit of $H$ has $|\Aut N|/|\Aut B|$ elements, and by Theorem~\ref{thm:byott}
\[
|\Aut N|\,e(G,N)=|\Aut G|\,e'(G,N)=|\Aut G|\,|\Aut N|\sum_B\frac1{|\Aut B|},
\]
where $B$ runs over the isomorphism classes with $(B,\circ)\cong G$ and $(B,+)\cong N$. The bijection does not change the last sum.
\end{proof}

The proof does not use the numbers in Table~\ref{tab:main}, nor the lists of regular subgroups. It also gives a finer statement. As $\widehat B$ has the same maps $\lambda_a$ as $B$, for $G\not\cong N$ both formulas in \eqref{eq:sym} also hold if we count, on both sides, only the skew braces with $|\{\lambda_a:a\in B\}|=m$, for each $m$. This finer symmetry was observed in \cite{NZ18}.

\subsection{The factor in the formula for Hopf--Galois structures}
The second formula in \eqref{eq:sym} can also be seen directly, by counting regular subgroups. This explains the factors $p^3-1$ and $p-1$ in Table~\ref{tab:main}.

\begin{proposition}\label{prop:fibre}
Let $p>3$, and let $(A,P)$ be $(C_p^3,M_1)$ or $(\Cpp,M_2)$. Let $\Omega$ be the set of all non-zero maps $\omega:A\times A\to A$ that are additive in each variable, with $\omega(a,a)=0$ and $\omega(\omega(a,b),c)=0$ for all $a,b,c$. Then
\[
e'(P,A)=|\Omega|\,e'(A,P),\qquad|\Omega|=\frac{|\Aut A|}{|\Aut P|}=\begin{cases}p^3-1&\text{if }A=C_p^3,\\p-1&\text{if }A=\Cpp.\end{cases}
\]
\lean{ePrime_M1_CpCubed_eq_card_altForms,ePrime_M2_Cp2xCp_eq_card_altForms}
\end{proposition}
\begin{proof}
For $\omega\in\Omega$ let $A_\omega$ be the set $A$ with the addition $a+b+\omega(a,b)$. This is associative, because both ways to add $a,b,c$ give $a+b+c+\omega(a,b)+\omega(a,c)+\omega(b,c)$. The multiples of an element are the same as in $A$, because $\omega(a,a)=0$. So $A_\omega$ is a non-abelian group with the exponent of $A$, and $A_\omega\cong P$.

A regular subgroup of $\Hol(A)$ of type $P$ is a skew brace $B$ with $(B,+)=A$ and $(B,\circ)\cong P$. Let $\omega\in\Omega$ be its form from Proposition~\ref{prop:form}. Then $\widehat B$ is a skew brace with additive group $A_\omega$ and with $(\widehat B,\circ)\cong A$. Conversely, let $\omega\in\Omega$, and let $C$ be a
skew brace with additive group $A_\omega$ and with $(C,\circ)\cong A$. The commutator of $A_\omega$ is $2\omega$, so the form of $C$ is $-\omega$, and the additive group of $\widehat C$ is $A$. If we change $\widehat C$ by the form $\omega$, we get $C$ back, so by the uniqueness in Proposition~\ref{prop:form} $\omega$ is the form of $\widehat C$. In the same way $-\omega$ is the form of $\widehat B$. So these two constructions are inverse to each other. So the regular subgroups
of $\Hol(A)$ of type $P$ correspond to the pairs of an element $\omega\in\Omega$ and a regular subgroup of $\Hol(A_\omega)$ of type $A$. This proves the first formula.

We count $\Omega$. The map $\omega$ depends only on classes modulo $R=\{a:\omega(a,\cdot)=0\}$, and its values lie in $R$. If $A=C_p^3$, then $R$ has dimension at least $1$, and $A/R$ has dimension at least $2$ because $\omega\neq0$ is alternating. So $R$ is one of the $p^2+p+1$ lines, and $\omega$ is one of the $p-1$ non-zero alternating forms $A/R\times A/R\to R$. If
$A=\Cpp$, then $\omega$ is determined by $t=\omega(e_1,e_2)$, which has order $p$. Write $t=r\,pe_1+n\,e_2$. Then $0=\omega(e_1,t)=nt$, so $n=0$, and $r\ne0$ is arbitrary. The numbers agree with $|\Aut A|/|\Aut P|$ by the table in Section~\ref{sec:prelim}.
\end{proof}

With Theorem~\ref{thm:byott} this gives $|\Aut P|\,e(A,P)=|\Aut A|\,e'(A,P)=|\Aut P|\,e'(P,A)=|\Aut A|\,e(P,A)$ again.

\begin{remark*}[The duality with generators]
For the skew braces of this section, the change of addition can also be seen as a change of generators. Let $A$ be $\Cpp$ or $C_p^3$. For $A=C_p^3$ we write $e_1=(0;1,0)$ and $e_2=(0;0,1)$, so that in both cases $(A,B,C)$ sends $e_1$ to $e_1+Az_0+Be_2$ and $e_2$ to $e_2+Cz_0$. Let $G$ be a
non-abelian regular subgroup of $\Hol(A)$. By Theorems~\ref{thm:family} and~\ref{thm:families} and Lemma~\ref{lem:line} we may assume, after a conjugation, that
\[
G=\bigl\langle\,[z_0,1],\ [e_1,X],\ [e_2,Y]\,\bigr\rangle,\qquad X=(a,b,c),\quad Y=(s,0,t),\quad bt=0,\quad q:=c-s\neq0 .
\]
Here $X$ and $Y$ commute. Put
\[
\sigma=[e_1,(0,0,-\tfrac q2)],\qquad\tau=[e_2,(\tfrac q2,0,0)] .
\]
Together with $[z_0,1]$ they generate a non-abelian regular subgroup. For $q=1$ it consists of the left multiplications of the group $(A,*)$ in Lemma~\ref{lem:transport}, which is $M_2$ or $M_1$. The dual of $G$ is
\[
\widehat G=\bigl\langle\,[z_0,1],\ \sigma X,\ \tau Y\,\bigr\rangle .
\]
So \emph{we keep the automorphisms $X$ and $Y$, and replace the generators $e_1,e_2$ of the abelian group by the generators $\sigma,\tau$ of the non-abelian group}. We can see why $\widehat G$ is abelian. In $\Hol(A)$ we have
\[
\tau\sigma=[q\,z_0,1]\,\sigma\tau,\qquad[e_2,Y][e_1,X]=[-q\,z_0,1]\,[e_1,X][e_2,Y] .
\]
In $\widehat G$ both effects occur together, and they cancel: the products $(\sigma X)(\tau Y)$ and $(\tau Y)(\sigma X)$ have the same automorphism, and they send $0$ to $e_1+e_2+(c-\frac q2)z_0$ and $e_1+e_2+(s+\frac q2)z_0$. These points are equal because $q=c-s$.

To compare this with Proposition~\ref{prop:form}, let $u$ have the class $(x,y)$ in $A/Z$, and let $D_u=(\frac{qy}2,0,-\frac{qx}2)$. The new addition is $u\oplus v=u+D_u(v)=u+v+\frac q2(yx'-xy')z_0$, and $\widehat G$ consists of the elements $[u,D_u\lambda_u]$. For $u=e_1$ and $u=e_2$ these are $\sigma X$ and $\tau Y$.

The simplest example is $X=(0,0,1)$ and $Y=1$, so $q=1$. In $G$ the elements $[e_1,X]$ and $[e_2,1]$ do not commute, because $X(e_2)=e_2+z_0$. In $\widehat G$ we have $\sigma X=[e_1,(0,0,\frac12)]$ and $\tau=[e_2,(\frac12,0,0)]$. Both products of these two are $[e_1+e_2+\frac12z_0,\,(\frac12,0,\frac12)]$.
\lean{existsUnique_isDual,lambdaFun_twist}
\notlean{the form with generators. It is an explanation, and no proof uses it. The Lean theorems state the duality with the form $\omega$}
\end{remark*}

\begin{example}\label{ex:notbiskew}
Let $B=\F^3$ with the usual addition, and let $\circ$ be given by the member $(0,1,0,1,0)$ of family (I) in Theorem~\ref{thm:families}. For $u=(z;x,y)$ and $u'=(z';x',y')$ this says
\[
u\circ u'=\Bigl(z+z'+\bigl(y-\tfrac{x(x-1)}2\bigr)x';\;x+x',\;y+y'+xx'\Bigr).
\]
Here $(B,\circ)\cong M_1$, and $Z$ is the set of all $(z;0,0)$. The commutator $k$ has first coordinate $-(xy'-yx')-\frac12xx'(x-x')$. It is not additive for $+$, only for $\circ$. For the form $\omega$ with first coordinate
$t(xy'-yx')$ one finds $k_\omega=-2tk$. So $\omega$ with $t=\frac12$ is the form in Proposition~\ref{prop:form}, and the two operations of $\widehat B$ are
\begin{align*}
u\oplus u'&=\bigl(z+z'+\tfrac12(xy'-yx');\;x+x',\;y+y'\bigr),\\
u\odot u'&=\bigl(z+z'+\tfrac12(xy'+yx'+xx');\;x+x',\;y+y'+xx'\bigr).
\end{align*}
The first is a Heisenberg group, and the second is visibly commutative. By Remark~\ref{rem:biskew} below, $B$ is not bi-skew.
\lean{NotBiSkew.circ_pt,NotBiSkew.circComm_pt,NotBiSkew.circComm_twist_pt,NotBiSkew.circComm_not_additive,NotBiSkew.form_isDual,NotBiSkew.dual_mul_pt,NotBiSkew.dual_circ_pt,NotBiSkew.not_isBiSkew,NotBiSkew.nonempty_mulEquiv_M1}
\notlean{that $Z$ is the set of all $(z;0,0)$, and that $k$ is additive for $\circ$. The other statements do not need this}
\end{example}

\subsection{When the operations can simply be exchanged}
The skew brace $B$ is \emph{bi-skew} if $(B,\circ,+)$ is a skew brace too. The following criterion is due to Caranti \cite[Theorem~3.1]{Car20}. We include a short proof.

\begin{lemma}\label{lem:biskew}
A skew brace $B$ is bi-skew if and only if
\begin{equation}\label{eq:biskew}
\lambda_{a+b}=\lambda_b\lambda_a\qquad(a,b\in B).
\end{equation}
\lean{isBiSkew_iff}
\end{lemma}
\begin{proof}
Let $\bar a$ be the inverse of $a$ in $(B,\circ)$. The law \eqref{eq:brace} for $(B,\circ,+)$ says that the map $b\mapsto\bar a\circ(a+b)$ is an automorphism of $(B,\circ)$ for every $a$. Now
$\bar a\circ(a+b)=\bar a+\lambda_{\bar a}(a)+\lambda_{\bar a}(b)=\bar a\circ a+\lambda_a^{-1}(b)=\lambda_a^{-1}(b)$. So the condition is that every $\lambda_a$ is an automorphism of $(B,\circ)$. We have
\[
\lambda_a(b\circ c)=\lambda_a(b)+\lambda_a\lambda_b(c),\qquad \lambda_a(b)\circ\lambda_a(c)=\lambda_a(b)+\lambda_{\lambda_a(b)}\lambda_a(c).
\]
So the condition is $\lambda_{a\circ b}=\lambda_a\lambda_b=\lambda_{\lambda_a(b)}\lambda_a$ for all $a,b$. As $a\circ b=a+\lambda_a(b)$, and $\lambda_a(b)$ can be any element of $B$, this is \eqref{eq:biskew}.
\end{proof}

\begin{remark}\label{rem:biskew}
At order $p^3$ not all skew braces are bi-skew. Let $N$ be $\Cpp$ or $C_p^3$, and let $B$ be given by the parameters $(a,b,c,s,t)$ of Theorem~\ref{thm:family} or of family (I) in Theorem~\ref{thm:families}. By
\eqref{eq:mul}, the first entries of $\lambda(x',y')\lambda(x,y)$ and $\lambda(x+x',y+y')$ differ by $bs\,xx'$, and the other entries agree. So $B$ is
bi-skew if and only if $bs=0$. Proposition~\ref{prop:biskewcount} counts these skew braces.
\lean{isBiSkew_cp2xCp_iff,isBiSkew_famOne_iff}
\end{remark}

\subsection{Beyond order \texorpdfstring{$p^3$}{p3}}
The thesis asked to what extent the symmetry holds for skew braces of $p$-power order. We give one positive and one negative answer. For the first let $c$ and $k$ be the commutators in $(B,+)$ and $(B,\circ)$, as before, and put
$D(a,b)=\lambda_a(b)-b$.

\begin{proposition}\label{prop:dual}
Let $B$ be a skew brace. Suppose that on $B/\Ann(B)$ the two operations agree and are commutative. Then $B$ is bi-skew.
If $B$ is finite of odd order, put
\[
a\oplus b=a+b-\tfrac12\bigl(c(a,b)+k(a,b)\bigr),\qquad a\odot b=a\oplus\lambda_a(b).
\]
Then $\widehat B=(B,\oplus,\odot)$ is a skew brace with the same $\lambda$-map as $B$, and
$a\mapsto-a+\frac12D(a,a)$ is an isomorphism $(B,\circ,+)\to\widehat B$. So the two groups are exchanged. Moreover $\widehat{\widehat B}=B$ and $\Aut(\widehat B)=\Aut(B)$.
\lean{swap,lambdaFun_twist,exists_braceIso_swap_dual,dual_add_iso,dual_circ_iso,dual_dual,isBraceMap_dual_iff}
\end{proposition}

The first part is close to \cite[Proposition~4.7]{Car20}. If $B$ is as in Proposition~\ref{prop:form} and the hypothesis holds, then $\Ann(B)=Z$ and the two duals agree: the form is
$-\frac12c$ if $k=0$, and $-\frac12k$ if $c=0$, and in the second case $k_\omega=2\omega$.

\begin{proof}
Put $A=\Ann(B)$. If $z\in A$, then $a\circ z=a+z$, so $\lambda_{a+z}=\lambda_a\lambda_z=\lambda_a$. By assumption $a+b$ and $b\circ a$ differ by an element of $A$,
so $\lambda_{a+b}=\lambda_{b\circ a}=\lambda_b\lambda_a$, and Lemma~\ref{lem:biskew} applies.

Now let $|B|$ be odd. The values of $c$ and $D$ lie in $A$. Both maps are additive in each variable; for the first variable of $D$ use
$\lambda_{a+b}=\lambda_a\lambda_b$, which holds because $a+b$ and $a\circ b$ also differ by an element of $A$. Both are $0$ if one argument lies in $A$. As $\lambda_a(b)$ and $b$ differ by
an element of $A$, both are invariant under every $\lambda_a$. From $a\circ b=a+b+D(a,b)$ we get
\begin{equation}\label{eq:ck}
k(a,b)=c(a,b)+D(a,b)-D(b,a),
\end{equation}
because the right side $z$ lies in $A$ and $z\circ(b\circ a)=z+b+a+D(b,a)=a\circ b$. So $\omega=-\frac12(c+k)$ satisfies the hypotheses of
Lemma~\ref{lem:twist} with $Z=A$, and $\widehat B$ is a skew brace.

Let $\varphi(a)=-a+\frac12D(a,a)$. Since $\varphi(a)$ and $-a$ differ by an element of $A$, we have $D(\varphi(a),\varphi(b))=D(a,b)$ and
$\omega(\varphi(a),\varphi(b))=\omega(a,b)$, and so $\varphi^2=1$. By \eqref{eq:ck}, $c+\omega$ is $\frac12(D(b,a)-D(a,b))$, and
$-a-b=-(a+b)+c(a,b)$. Therefore
\[
\varphi(a)\oplus\varphi(b)=-(a+b)+\tfrac12\bigl(D(a,a)+D(b,b)+D(b,a)-D(a,b)\bigr)=\varphi(a\circ b).
\]
Since $\varphi(x+z)=\varphi(x)-z$ for $z\in A$, this gives
$\varphi(a+b)=\varphi(a\circ b)+D(a,b)=\varphi(a)\odot\varphi(b)$. So $\varphi$ is an isomorphism.

Finally consider $\widehat B$. On $A$ the two sums agree, and $A\le\Ann(\widehat B)$, because $\omega$ is $0$ if one argument lies in $A$ and $\lambda$ has not changed. For the same
reason $D$ has not changed. The commutator in $(B,\oplus)$ is $\hat c=c+2\omega=-k$, with values in $A$, and $a\odot b=(a\oplus b)+D(a,b)$. So $\widehat B$ satisfies the hypothesis.
Now \eqref{eq:ck} for $\widehat B$ gives $\hat k=-c$. Its form is $-\frac12(\hat c+\hat k)=-\omega$, so $\widehat{\widehat B}=B$. An automorphism of $B$ preserves $c$, $k$ and $\lambda$, so it
is an automorphism of $\widehat B$. The converse follows from $\widehat{\widehat B}=B$.
\end{proof}

The negative answer concerns the elementary abelian group $C_p^4=C_p\times C_p\times C_p\times C_p$ and the group $M_1\times C_p$, which is a semidirect product $C_p^3\rtimes C_p$. As in the table of Section~\ref{sec:pairs}, they are the abelian and the non-abelian version of each other. So this is a pair for which one could expect the symmetry.

\begin{proposition}\label{prop:fail}
Let $p>3$, $A=C_p^4$ and $P=M_1\times C_p$. Then
\[
\et(A,P)<\et(P,A)\qquad\text{and}\qquad|\Aut P|\,e(A,P)<|\Aut A|\,e(P,A).
\]
\lean{eTilde_CpFourth_M1xCp_lt,card_mulAut_mul_hgsCount_lt}
\end{proposition}

\emph{Why the symmetry stops.} A dual needs a form $\omega$ that is invariant under all $\lambda_a$, has values in the annihilator, and makes the non-abelian operation abelian. If $(B,+)$ is non-abelian and $(B,\circ)$ is abelian, then $-\frac12c$ is such a form, where $c$ is the commutator of $+$. If $(B,+)$ is abelian and $(B,\circ)$ is not, then at order $p^3$ the commutator
subgroup of $(B,\circ)$ is also contained in the annihilator (Lemma~\ref{lem:Zann}). At order $p^4$ this can fail: a commutator $w$ in $(B,\circ)$ may have $\lambda_w\neq1$. Then the maps $\lambda_a$ do not all commute, and they cannot be the maps of a skew brace in which $\circ$ is abelian. This is the obstruction that we use. It is not the only one: even if all commutators of $(B,\circ)$ lie in the annihilator, there may be no invariant form $\omega$ with $k_\omega=-k$, in the notation of Proposition~\ref{prop:form}.

So the construction of Section~\ref{sec:duality} still works in one direction, but not in the other. It sends the skew braces with $(B,\circ)\cong A$ and $(B,+)\cong P$ to different skew braces with the two groups exchanged, and it misses every skew brace in which the maps $\lambda_a$ do not commute. The proof makes this precise.

\begin{proof}
\emph{The map.} Let $(B,\circ)\cong A$ and $(B,+)\cong P$. Let $c$ be the commutator in $(B,+)$, and let $T$ be the commutator subgroup of $(B,+)$. It has order $p$ and is central. Every $\lambda_a$ maps $T$ to itself, and it has $p$-power order, so it is the identity on $T$. For $z\in T$ and $a\in B$ we have
$z+\lambda_z(a)=z\circ a=a\circ z=a+z=z+a$, so $\lambda_z=1$. Hence $T\le\Ann(B)$.

Put $\omega=-\frac12c$. We check the hypotheses of Lemma~\ref{lem:twist} for $Z=T$. Commutators are central in $(B,+)$, so $c$ is additive in each variable, and it is $0$ if one argument is in $T$. Clearly $c(a,a)=0$. As $\lambda_x$ is an automorphism of $(B,+)$, $c(\lambda_x(a),\lambda_x(b))=\lambda_x(c(a,b))=c(a,b)$. So we get a skew brace $B'=(B,\oplus,\odot)$ with the
same maps $\lambda_a$, and $T\le\Ann(B')$. The commutator in $(B,\oplus)$ is $c+2\omega=0$, and the multiples $na$ do not change because $\omega(a,a)=0$. So $(B,\oplus)\cong A$.

\emph{A uniqueness statement.} Modulo $T$ the operations $+$ and $\oplus$ agree, and so do $\circ$ and $\odot$. Let $U=B/T$ with these operations. It is a skew brace whose two groups are abelian, and $(U,+)\cong\F^3$. Let $\delta:U\times U\to T$ be additive in each variable, with $\delta(a,a)=0$, and suppose that
\begin{equation}\label{eq:delta}
\delta(\lambda_x(a),\lambda_x(b))=\delta(a,b)\quad\text{and}\quad\delta(a,\lambda_a(b))=\delta(b,\lambda_b(a))\qquad(a,b,x\in U).
\end{equation}
We claim that $\delta=0$. If not, let $R\neq U$ be the subgroup of all $b$ with $\delta(a,b)=0$ for all $a$. Every $\lambda_x$ maps it to itself. The maps $\lambda_x$ form a $p$-group, which acts on the vector space $U/R\neq0$. So it fixes a vector that is not $0$: there is $b\notin R$ with $\lambda_a(b)\in b+R$ for all $a$. As $(U,\circ)$ is
abelian, $a+\lambda_a(b)=b+\lambda_b(a)$, and so $\lambda_b(a)\in a+R$ as well. Now the second part of \eqref{eq:delta} says $\delta(a,b)=\delta(b,a)=-\delta(a,b)$. So $\delta(a,b)=0$ for all $a$, and $b\in R$, a contradiction.

\emph{The group $(B,\odot)$ is isomorphic to $P$.} By \eqref{eq:odot}, $a\odot b=a\circ b-\frac12c(a,\lambda_a(b))$. As $(B,\circ)$ is abelian, the commutator in $(B,\odot)$ is
\begin{equation}\label{eq:odotcomm}
k'(a,b)=-\tfrac12\bigl(c(a,\lambda_a(b))-c(b,\lambda_b(a))\bigr).
\end{equation}
If $\odot$ were commutative, then $c$ would satisfy \eqref{eq:delta}, and $c$ would be $0$. So $(B,\odot)$ is not abelian. By \eqref{eq:odotcomm} its commutators lie in $T$, so its commutator subgroup is $T$. By Proposition~\ref{prop:orders}, which applies because $4<p$, it has exponent $p$.

These properties determine the group. The commutator is an alternating form on the quotient $\F^3$ by $T$. The dimension is odd, so there is $r\notin T$ with $k'(r,\cdot)=0$, that is, $r$ is central. Choose $u,v$ with $k'(u,v)\neq0$. They generate a group $M$ of order $p^3$ and exponent $p$ that contains $T$, so $M\cong M_1$. The centre of $M$ is $T$, so $r\notin M$. Hence
$(B,\odot)$ is the direct product of $M$ and $\langle r\rangle$, and it is isomorphic to $P$.

\emph{The map is injective.} Let $(B,+_1,\circ_1)$ and $(B,+_2,\circ_2)$ be skew braces as above on the same set, which both give $(B,\oplus,\odot)$. Then they have the same maps $\lambda_a$ and the same $T$, the commutator subgroup of $(B,\odot)$, and so the same $U$. Let $c_1$ and $c_2$ be the commutators in $(B,+_1)$ and $(B,+_2)$. They are functions on $U\times U$, and on $U$ the operations $+_1$, $+_2$ and $\oplus$ agree, so both are additive in each variable for $\oplus$. By \eqref{eq:odotcomm} the difference
$\delta=c_1-c_2$ satisfies \eqref{eq:delta}. So $\delta=0$, and $a+_1b=a\oplus b\oplus\frac12c_1(a,b)=a+_2b$. Then also $\circ_1=\circ_2$.

The construction uses only $T$, $c$ and $\lambda$, so it commutes with bijections of sets. Hence an isomorphism $B_1\to B_2$ is an isomorphism $B_1'\to B_2'$, and by the injectivity just proved the converse holds too. So the map $B\mapsto B'$ is injective on isomorphism classes, and $\Aut(B')=\Aut(B)$.

\emph{The map is not onto.} Consider these maps of $V=\F^4$, where $v=(v_1,v_2,v_3,v_4)$:
\begin{align*}
X(v)&=(v_1+1,\,v_2,\,v_3+2v_2,\,v_4+v_3+v_2), & Y(v)&=(v_1,\,v_2+1,\,v_3+v_1,\,v_4),\\
W(v)&=(v_1,\,v_2,\,v_3+1,\,v_4+v_1), & D(v)&=(v_1,\,v_2,\,v_3,\,v_4+1).
\end{align*}
They lie in $\Hol(V)$. One checks that $XY=WYX$, that $W$ commutes with $X$ and $Y$, and that $D$ commutes with all of them. Moreover $X^n(v)=(v_1+n,\,v_2,\,v_3+2nv_2,\,v_4+nv_3+n^2v_2)$. So all four maps have order $p$, and the group $H$ that they generate has order at most $p^4$. It is transitive, because we can adjust
$v_1,v_2,v_3,v_4$ in turn with powers of $X,Y,W,D$. So $H$ is regular, and $H\cong M_1\times C_p$. The linear parts of $X$ and $Y$ do not commute: their commutator is the linear part of $W$. So $H$ gives a skew brace with $(B,\circ)\cong P$ and $(B,+)\cong A$ in which the maps $\lambda_a$ do not all commute.
This property does not change under isomorphism, so this skew brace is not isomorphic to any $B'$.

This proves the first inequality. For the second, recall from the proof of Theorem~\ref{thm:duality} that $|\Aut N|\,e(G,N)=|\Aut G|\,|\Aut N|\sum_B1/|\Aut B|$. The map $B\mapsto B'$ keeps each term $1/|\Aut B|$, and the class that it misses contributes a further positive term.
\end{proof}

This cannot happen for the skew braces in Theorem~\ref{thm:duality}: there $Z\le\Ann(B)$, and $B/Z$ has order $p^2$, so the maps $\lambda_a$ always commute. The skew braces with additive group $C_p^4$ that are not right nilpotent are described in \cite{PSN22}.

For $p=5$ two independent computer counts give $|\Aut A|\,e(P,A)=9\,|\Aut P|\,e(A,P)$. About three quarters of the left side come from skew braces in which the maps $\lambda_a$ commute. So most of the difference is due to the second obstruction.

\subsection{A family for which the symmetry holds}
In the proof of Theorem~\ref{thm:duality} the subgroup $Z$ has two roles: the forms are functions on $B/Z$, and their values lie in $Z$. For larger groups we separate the two roles. The forms are functions on $B/Z$, where $Z$ is the centre of the non-abelian operation, and their values lie in the commutator subgroup $T$. For the following groups $T$ and $Z$ are always invariant under the maps $\lambda_a$.

\begin{proposition}\label{prop:cyclic}
Let $3\le n<p$. Let $A=C_{p^{n-1}}\times C_p$, and let $P=C_{p^{n-1}}\rtimes C_p$ be non-abelian. Then
\[
\et(A,P)=\et(P,A)\qquad\text{and}\qquad|\Aut P|\,e(A,P)=|\Aut A|\,e(P,A).
\]
\lean{symmetry_of_cyclic_index_p}
\end{proposition}
For $n=3$ this is the pair $\Cpp$, $M_2$ of Theorem~\ref{thm:duality}. So one half of Theorem~\ref{thm:duality} extends to larger groups. The other half does not extend in the same way, by Proposition~\ref{prop:fail}.

\begin{proof}
We use that $P=\langle x,y\mid x^{p^{n-1}}=y^p=1,\ yxy^{-1}=x^{1+p^{n-2}}\rangle$, and that $P$ is the only non-abelian group of order $p^n$ with an element of order $p^{n-1}$ \cite[Chapter~I, \S14]{Hup67}. We have $(x^iy^j)^p=x^{ip}$. So the centre $\langle x^p\rangle$ of $P$ is the set of $p$-th powers and has order $p^{n-2}$. The quotient by the centre is $C_p^2$, and the commutator subgroup $\langle x^{p^{n-2}}\rangle$ has order $p$.

Let one of the groups $(B,+)$, $(B,\circ)$ be isomorphic to $A$ and the other to $P$. Let $Z$ be the centre and $T$ the commutator subgroup of the non-abelian one.

\emph{Claim: $T\le\Ann(B)$, $Z$ is invariant under all $\lambda_a$ and a normal subgroup of both groups, and $B/Z\cong C_p^2$ for both operations.} Here $B/Z$ is a skew brace: as $a\circ Z=a+\lambda_a(Z)=a+Z$, the cosets of $Z$ are the same for both operations.

First let $(B,\circ)\cong P$. Let $x\in B$ and $\alpha=\lambda_x$. The $p$-th power of $x$ in $(B,\circ)$ is
\[
x+\alpha(x)+\dots+\alpha^{p-1}(x)=\sum_{j=0}^{p-1}\binom p{j+1}(\alpha-1)^j(x).
\]
This follows from $\alpha^i=(1+(\alpha-1))^i$. The order of $\alpha$ is a power of $p$, so $C\rtimes\langle\alpha\rangle$ is a $p$-group for every $\alpha$-invariant subgroup $C\neq0$ of $(B,+)$. It is nilpotent, so $(\alpha-1)(C)$ is a proper subgroup of $C$. Hence $(\alpha-1)^n=0$. Only the terms with $j+1\le n<p$ remain, and their coefficients are divisible by $p$. So the $p$-th powers of $(B,\circ)$ lie in $pB=\{pb:b\in B\}$. Both sets have $p^{n-2}$ elements, so $Z=pB$. Hence $Z$ is invariant under
$\Aut(B,+)$, it is cyclic for $+$, and $B/Z\cong C_p^2$ for $+$; for $\circ$ this is clear. By Proposition~\ref{prop:orders}, $T$ is contained in the set of the $p$ elements $t\in Z$ with $pt=0$, so it is equal to this set, and it is also invariant. Every $\lambda_a$ has $p$-power order and $|T|=p$, so $\lambda_a$ is the identity on $T$. For $t\in T$ we get $a+t=a\circ t=t\circ a=t+\lambda_t(a)$, so $\lambda_t=1$, and $T\le\Ann(B)$.

Now let $(B,+)\cong P$. Then $Z$ and $T$ are invariant under $\Aut(B,+)$. As before, $\lambda_a$ is the identity on $T$, and $t+\lambda_t(a)=t\circ a=a\circ t=a+t=t+a$ for $t\in T$, so $T\le\Ann(B)$. For $z,z'\in Z$ we have $z\circ z'=z+\lambda_z(z')\in Z$, so $Z$ is a subgroup of the abelian group $(B,\circ)$. The skew brace $B/Z$ has order $p^2$ and additive group $C_p^2$, and by Proposition~\ref{prop:orders} its other group is $C_p^2$ too. This proves the claim.

\emph{The forms.} Let $\omega:B/Z\times B/Z\to T$ be additive in each variable for $+$, with $\omega(a,a)=0$. There are $p$ such maps, and they form a group. Every $\lambda_a$ acts on $B/Z\cong\F^2$ with $p$-power order, so with determinant $1$, and it is the identity on $T$. So $\omega$ is invariant. As $T\le Z$, it is $0$ if one argument is in $T$. So Lemma~\ref{lem:twist}, with $T$ in place of $Z$, gives a skew brace $B^\omega$ with $T\le\Ann(B^\omega)$. The commutator in $(B,\oplus)$ is $c+2\omega$, and the
commutator in $(B,\odot)$ is $k+k_\omega$, with the notation of the proof of Proposition~\ref{prop:form}. Modulo $T$, and so also modulo $Z$, the operations do not change.

We show that $c$, $k$ and $k_\omega$ are functions on $B/Z\times B/Z$ with values in $T$. For $c$ and $k$ this holds because each of them is $0$ or the commutator of the non-abelian operation, which has centre $Z$ and commutator subgroup $T$. For $k_\omega$ it holds because the action of $\lambda_a$ on the skew brace $B/Z$ depends only on the class of $a$. It follows that $Z$ is central for $\oplus$ and for $\odot$.
On $T$ all four operations agree. The commutators $k$ and $k+k_\omega$ have central values, so they are additive in each variable for $\circ$ and for $\odot$ respectively. These operations agree on $B/Z$, hence $k_\omega$ is additive in each variable for $\circ$.

Now we argue as for Proposition~\ref{prop:form}. The maps $B/Z\times B/Z\to T$ that are additive in each variable for $\circ$ and $0$ if $a=b$ are a group of order $p$, and $k$ and $k_\omega$ are among them. There is an $a\notin Z$ whose class in $B/Z$ is fixed by all $\lambda_b$. As $\circ$ and $+$ are commutative on $B/Z$, it follows that $\lambda_a$ is the identity on $B/Z$, and
$k_\omega(a,b)=2\omega(a,b)$. So $k_\omega\neq0$ if $\omega\neq0$, and $\omega\mapsto k_\omega$ is a bijection between two groups of order $p$. If $(B,+)$ is non-abelian, then $\oplus$ is abelian exactly for $\omega=-\frac12c$. If $(B,\circ)$ is non-abelian, then $\odot$ is abelian exactly for the one $\omega$ with $k_\omega=-k$. In both cases $\omega\neq0$. So there is exactly one $\omega$ for which the
non-abelian operation of $B$ becomes abelian in $\widehat B=B^\omega$, and the other operation becomes non-abelian.

\emph{The duality.} The multiples $ma$, $m\in\Z$, do not change, so $(\widehat B,+)$ has exponent $p^{n-1}$, and by Proposition~\ref{prop:orders} so does $(\widehat B,\circ)$. Hence the abelian group of $\widehat B$ is isomorphic to $A$, and the non-abelian one to $P$. Its centre contains $Z$ and has the same order, so it is $Z$. Its commutator subgroup is contained in $T$, so it is $T$. As $\oplus$ and $+$ agree on $B/Z$ and on $T$, the forms for $\widehat B$ are the forms for $B$. The form $-\omega$ changes $\widehat B$ back to $B$, so $\widehat{\widehat B}=B$ by uniqueness. An isomorphism of skew braces respects $Z$, $T$ and the form, again by uniqueness. The rest of the proof of
Theorem~\ref{thm:duality} applies without change.
\end{proof}

There are ten non-abelian groups of order $p^4$ for $p>3$. For $p=5$ we compared each of them with the abelian group that has the same number of elements of each order, by a computer count. The symmetry of $e$ holds only for the pair in Proposition~\ref{prop:cyclic}, where both sides of the formula are $11\,250\,000$. We also have a proof of this for all $p>3$, which is longer and is not included here. For $n\ge5$ there are other such pairs. An example, for $p\ge7$, is $C_{p^3}\times C_{p^2}$ and the group $C_{p^3}\rtimes C_{p^2}$ of order $p^5$ whose commutator subgroup has order $p$; here no element has order $p^{4}$. This is not formalised, and will be treated elsewhere.

\subsection{The number of bi-skew braces}
We return to order $p^3$, and count the skew braces to which Remark~\ref{rem:biskew} applies.

\begin{proposition}\label{prop:biskewcount}
Let $p>3$. The numbers of isomorphism classes of skew braces of order $p^3$ that are bi-skew are as follows.
\begin{center}
\begin{tabular}{llll}
\toprule
$(B,+)$ & $(B,\circ)$ & All & Bi-skew\\
\midrule
$C_{p^3}$ & $C_{p^3}$ & $3$ & $2$\\
$\Cpp$ & $\Cpp$ & $9$ & $7$\\
$\Cpp$ or $M_2$ & the other of the two & $4p+1$ each & $2p+3$ each\\
$M_2$ & $M_2$ & $(p-1)(4p+1)$ & $(p-1)(2p+3)$\\
$C_p^3$ & $C_p^3$ & $5$ & $4$\\
$C_p^3$ or $M_1$ & the other of the two & $2p+1$ each & $p+2$ each\\
$M_1$ & $M_1$ & $2p^2-p+3$ & $(p-1)(p+2)$\\
\midrule
\multicolumn{2}{l}{Sum} & $6p^2+8p+23$ & $3p^2+8p+18$\\
\bottomrule
\end{tabular}
\end{center}
Theorem~\ref{thm:duality} concerns the $12p+4$ skew braces whose two groups are not isomorphic. They form $6p+2$ pairs $\{B,\widehat B\}$. Here $B$ is bi-skew if and only if $\widehat B$ is bi-skew, and this holds for $6p+10$ of the $12p+4$ skew braces.
\lean{isBiSkew_twist_iff}
\notlean{the numbers of bi-skew ones. They would need the lists of representatives as separate statements. They were checked by computer for $p=5$. The numbers of all skew braces, and that $B$ is bi-skew if and only if $\widehat B$ is, are proved in Lean}
\end{proposition}
\begin{proof}
\emph{The cyclic case.} In the notation of the proof of Theorem~\ref{thm:cyclic}, $\lambda_u=\beta^k$ for $u=s_k(\beta)$. If $\beta^p=1$, then only $k$ modulo $p$ matters, and $k\equiv u\pmod p$. So \eqref{eq:biskew} holds. If $\beta=1+pm$ with $p\nmid m$, then $\beta$ has order $p^2$, and $s_k(\beta)\equiv k+pm\frac{k(k-1)}2\pmod{p^2}$ is not additive in $k$ modulo $p^2$. So \eqref{eq:biskew} fails.

\emph{The additive groups $\Cpp$ and $C_p^3$.} We count the representatives with $bs\neq0$ in Tables~\ref{tab:orbits} and~\ref{tab:elemorbits}. In Table~\ref{tab:orbits} there are $2$ with $c=s$ and $2(p-1)$ with $c\neq s$. In Table~\ref{tab:elemorbits} there is one with $c=s$, and there are $(p-2)+1$ with $c\neq s$.

\emph{The additive groups $M_2$ and $M_1$, family} (I). In the proof of Lemma~\ref{lem:transport}(iii) the element $[u,\lambda_u]$ is written as $v\mapsto u*\mu_u(v)$ with $\mu_u=D_u^{-1}\lambda_u$. So the maps of the skew brace with addition $*$ are the $\mu_u$. As $D_u=(\frac y2,0,-\frac x2)$, we get from \eqref{eq:mul} that $\mu_u$ is given by the formula for $\lambda$ with the parameters
\[
\bigl(a+\tfrac b2,\;b,\;c+\tfrac12,\;s-\tfrac12,\;t\bigr).
\]
The classes modulo $Z$ add in the same way for $*$ and for $+$. So the calculation in Remark~\ref{rem:biskew} shows that the skew brace is bi-skew if and only if $b(s-\frac12)=0$. Let $b\neq0$, so $t=0$. By \eqref{eq:conj} with $n=1$, and by Lemma~\ref{lem:elemconj} with $e=ln$, the group $K$ does not change $c$ and $s$, we can make $a=0$, and $b$ is changed to $b/l^2$ or to $bn/l^2$, respectively. So for each value of $\delta=c-s$ there are $2p$ classes with $b\neq0$ for $M_2$, and $p$ for $M_1$. Of these, $2$ and $1$ have $s=\frac12$. By Propositions~\ref{prop:M2orbits} and~\ref{prop:M1one}, the number of bi-skew classes for each $\delta$ is $4p+1-2(p-1)=2p+3$ and $2p+1-(p-1)=p+2$.

\emph{Family} (II). Here $D_\rho=1$, so $\mu_\rho=\lambda_\rho=(\frac r\kappa,\frac1\kappa,0)$, and the third entry of $\mu_\sigma$ is $\frac12$. By \eqref{eq:mul}, $\mu_\rho$ and $\mu_\sigma$ do not commute. But $\rho*\sigma=\sigma*\rho$, so \eqref{eq:biskew} fails.

\emph{The last statement.} The skew brace $\widehat B$ has the same maps $\lambda_a$ as $B$. These depend only on the class of $a$ modulo $Z$, and modulo $Z$ the two additions agree. So \eqref{eq:biskew} holds for $B$ if and only if it holds for $\widehat B$. The numbers follow from the table.
\end{proof}

\section{A geometric view}\label{sec:geometry}
\notlean{this section is an interpretation, and no formal proof uses it}

The parameters in Sections~\ref{sec:mixed} to~\ref{sec:M1} have a geometric meaning. We describe it here, because it suggests what to do for larger groups. Nothing in this section is used in the proofs above.

\subsection{Regular subgroups as points of a variety}
By Theorem~\ref{thm:family}, the regular subgroups of $\Hol(\Cpp)$ are the points over $\F$ of the algebraic set
\[
\mathcal X:\quad bt=0\qquad\text{in the space with coordinates }(a,b,c,s,t).
\]
It has dimension $4$. It is the union of the two hyperplanes $b=0$ and $t=0$, which meet in a space of dimension $3$. So it has $2p^4-p^3$ points. The regular subgroups of type $\Cpp$ are the points of the closed subset $c=s$, which has $2p^3-p^2$ points, and those of type $M_2$ are the points of its open complement.
The group $\Aut(\Cpp)$ acts by the formulas \eqref{eq:conj}, and skew braces up to isomorphism are the orbits.

This is not special to $\Cpp$. Let $V=\F^n$ with $n<p$. We write an affine map as a matrix of size $n+1$, and its logarithm in the same way:
\[
[u,\lambda_u]=\begin{pmatrix}\lambda_u&u\\0&1\end{pmatrix},\qquad \log[u,\lambda_u]=\begin{pmatrix}L_v&v\\0&0\end{pmatrix}.
\]
Let $H$ be a regular subgroup of $\Hol(V)$. After conjugation its elements are unitriangular matrices. As $n+1\le p$, the logarithm is defined, and by the correspondence of Lazard the logarithms of the elements of $H$ form a Lie algebra $\mathfrak h$ with $p^n$ elements. If an element of $\mathfrak h$ has $v=0$, then its exponential fixes $0$, so it is $1$.
Hence $\mathfrak h$ contains exactly one element for each $v\in V$, and $L_v$ depends linearly on $v$. Put $v\cdot w=L_v(w)$. That $\mathfrak h$ is a Lie algebra of nilpotent matrices means
\begin{equation}\label{eq:prelie}
(v\cdot w)\cdot x-v\cdot(w\cdot x)=(w\cdot v)\cdot x-w\cdot(v\cdot x),\qquad L_v^n=0 .
\end{equation}
A bilinear product with the first property is called a \emph{pre-Lie} product. Conversely, a product with \eqref{eq:prelie} gives a Lie algebra of nilpotent matrices. Indeed, by \eqref{eq:prelie} the commutator of the matrices for $v$ and $w$ is the matrix for $v\cdot w-w\cdot v$, and the $(n+1)$-st power of each matrix is $0$. By Engel's theorem this algebra is conjugate to an algebra of strictly triangular matrices of size $n+1\le p$. So Lazard's correspondence applies again, and the exponentials form a group $H$ of order $p^n$. The exponential of the element for $v$ sends $0$ to
$\bigl(1+\frac1{2!}L_v+\dots+\frac1{n!}L_v^{n-1}\bigr)(v)$. The matrix in brackets is invertible, so this is $0$ only for $v=0$. So only the identity of $H$ fixes $0$, the orbit of $0$ has $|H|=|V|$ elements, and $H$ is regular.

In this way the skew braces with additive group $V$ correspond to the products \eqref{eq:prelie}, isomorphic skew braces to isomorphic products, and those with $\circ$ commutative to the products that are commutative, and then also associative. For the second statement, note that conjugation by a linear map $g$ sends the logarithm with entries $L_v$ and $v$ to the one with entries $gL_vg^{-1}$ and $gv$. See
\cite{Smo22} for the general theory of this correspondence, and \cite{CDS06} for the commutative case. The conditions \eqref{eq:prelie} are polynomial equations in the $n^3$ coefficients of the product. For $L_v^n=0$ this uses that its entries are polynomials of degree $n<p$ in the coordinates of $v$, so they vanish for all $v$ only if their coefficients vanish. So for each $n$ there is one algebraic set $\mathcal X_n$, defined by equations with integer coefficients, and for every $p>n$ the total number of regular subgroups of $\Hol(\F^n)$ is its number of points over $\F$. For $n=2$ and $n=3$
this number is
\[
|\mathcal X_2(\F)|=p^2,\qquad |\mathcal X_3(\F)|=e'(C_p^3,C_p^3)+e'(M_1,C_p^3)=p^3(p^4+2p^3-p-1),
\]
by Example~\ref{ex:p2} and Proposition~\ref{prop:elemeprime}.

What does this give? It shows that one system of equations describes all primes $p>n$, although this alone does not imply that the number of points is a polynomial in $p$. It also separates two kinds of parameters in Tables~\ref{tab:orbits} and~\ref{tab:elemorbits}. A parameter $w\in\F$ describes a family of orbits of dimension $1$; this is why the numbers of orbits grow with $p$. A representative $\varepsilon\in\{1,\nu\}$ describes two orbits that become one over a larger field, in which $\nu$ is a square. But the geometry does not replace the calculation of the points and of the orbits. It also does not make the symmetry obvious, since the two sets have very different sizes: $e'(P,A)$ and $e'(A,P)$ are polynomials in $p$ of degrees $7$ and $4$ for $A=C_p^3$, and of degrees $4$ and $3$ for $A=\Cpp$. Proposition~\ref{prop:fibre} describes how they are related: over $\F$, the first is a disjoint union of sets with as many points as the second, one for each element of $\Omega$.

\subsection{Bilinear forms}
Let $V=\F^n$ with $p$ odd, and let $L$ be a subspace of $V$. For a bilinear map $D:V/L\times V/L\to L$ put
\begin{equation}\label{eq:bilinear}
u\circ v=u+v+D(u,v),\qquad\text{so that }\lambda_u(v)=v+D(u,v).
\end{equation}
This is a skew brace for every $D$, because $\lambda_{u\circ v}=\lambda_u\lambda_v$. These are the skew braces with $L\le\Ann(B)$ in which the $\lambda_u$ are the identity on $V/L$. Indeed, in such a skew brace $D(u,v)=\lambda_u(v)-v$ lies in $L$, is additive in $v$, and depends only on $v$ modulo $L$. As $u\circ v$ and $u+v$ differ by an element of $L\le\Ann(B)$, we have $\lambda_{u+v}=\lambda_{u\circ v}=\lambda_u\lambda_v$, so $D$ is additive in $u$ as well. We can write $D=S+\Lambda$, where $S$ is symmetric and $\Lambda$ is alternating. The commutator of $\circ$ is $2\Lambda$. By Proposition~\ref{prop:dual}, the form of the duality is $-\Lambda$, and
\[
u\oplus v=u+v-\Lambda(u,v),\qquad u\odot v=u+v+S(u,v).
\]
So for these skew braces the duality is simply the decomposition of a bilinear form into its symmetric and its alternating part, and this holds for every $n$. To classify them is a problem of linear algebra.

Let $p>3$ and $n=3$. For $L=Z$ we get the rows with $b=0$ in Table~\ref{tab:elemorbits}, and $D$ is the matrix in Lemma~\ref{lem:elemconj}. If $D$ is symmetric, it is a quadratic form in two variables, and we classify it up to a scalar factor, because the automorphisms of $Z$ also act. It has rank $0$, rank $1$, or rank $2$, and
in rank $2$ there are two classes, with and without an isotropic line. These are four of the five skew braces with both groups isomorphic to $C_p^3$.

The fifth is $(0,1,1,1,0)$. For its operation $\circ$ the powers of $(0;1,0)$ are the points
\[
\bigl(\tbinom x3;\;x,\;\tbinom x2\bigr),\qquad x\in\F,
\]
on a twisted cubic, as the powers in Example~\ref{ex:p2} lie on a parabola. In \eqref{eq:prelie} it corresponds to the algebra $\xi\,\F[\xi]/(\xi^4)$.

For $n=4$ the construction \eqref{eq:bilinear} leads to bilinear forms in three variables if $\dim L=1$, and to pairs of bilinear forms in two variables if $\dim L=2$. The skew brace without a dual in the proof of Proposition~\ref{prop:fail} is not of this kind, and neither are the skew braces of order $p^3$ that are not bi-skew, although these have a dual. So bilinear forms describe one part of the classification for every $n$, and the rest needs other methods.

\section{The primes 2 and 3}\label{sec:small}

The formulas in Table~\ref{tab:main} are for $p>3$. For $p=2$ and $p=3$ the numbers were determined in \cite{NZ18}. An enumeration
with the computer algebra system GAP confirms them, except for two values at $p=3$:
\begin{center}
\begin{tabular}{lll}
\toprule
 & Value in \cite{NZ18} & Corrected value\\
\midrule
$e(M_1,M_1)$ & $317$ & $318$\\
$e(C_3^3,M_1)$ & $1300$ & $1326$\\
\bottomrule
\end{tabular}
\end{center}
The numbers $\et(G,N)$ are not affected, and neither is \cite{NZ19}, which assumes $p>3$. The enumeration also shows that the symmetry \eqref{eq:sym} holds at $p=3$ and
fails at $p=2$. So the prime $2$ has to be excluded in Theorem~\ref{thm:duality}. At $p=3$ the numbers are symmetric, but our duality does not explain this. For example, the member $(0,1,1,1,0)$ of family (I) in Theorem~\ref{thm:families} has $(B,+)\cong C_3^3$ and $(B,\circ)\cong C_9\times C_3$.
Adding an alternating form does not change the multiples $na$, so $(B,\oplus)$ always has exponent $3$, and the two groups cannot be exchanged in this way.

The two wrong values come from the lemma of the thesis that lists the regular subgroups of $\Hol(M_1)$ whose image in $\Aut(M_1)$ has order $3$. Three families there share a parameter with the range $1,\dots,p-1$. In two of them the value $0$ is also allowed, so two regular subgroups were lost. We found this by the enumeration.
We now prove the two corrected values. For all other values with $p\le3$ we refer to \cite{NZ18} and to the enumeration. For $p=3$ the regular subgroups of
$\Hol(M_1)$ are given, up to conjugation by $K$, by the same two families as for $p>3$. Only their isomorphism types change, because elements of order $9$ occur.

\begin{proposition}\label{prop:three}
Let $p=3$. Then $e'(M_1,M_1)=318$ and $e'(C_3^3,M_1)=51$. Hence $e(M_1,M_1)=318$ and $e(C_3^3,M_1)=1326$.
\lean{hol_pow_three,famOne_iso_iff_three,famTwo_iso_M1_three,ePrime_CpCubed_M1_three,ePrime_M1_M1_three,hgs_M1_M1_three,hgs_CpCubed_M1_three}
\end{proposition}
\begin{proof}
By Proposition~\ref{prop:M1transport} we count the regular subgroups $H$ of $V\rtimes K$. By Proposition~\ref{prop:M1fam}, $H$ is conjugate under $K$ to a member of
family (I) if it fixes $Z$, and of family (II) if not.

\emph{Types.} Let $h=[(z;x,y),(A,B,C)]\in V\rtimes P$. As a $4\times4$ matrix over $\mathbb F_3$ it is unipotent, so $h^3-1=(h-1)^3$, and this gives
$h^3=[xBC\rho,1]$. In family (I) we have $B=bx$ and $C=cx+ty$ with $bt=0$, so $h^3=[bc\,x^3\rho,1]$. Hence $H(a,b,c,s,t)$ has exponent $3$ exactly when
$bc=0$. As in Proposition~\ref{prop:elemtypes}, it is abelian exactly when $c=s$. In family (II) we have $C=0$, so the exponent is $3$, and the group is
not abelian. So every member of family (II) is isomorphic to $M_1$.

\emph{Numbers.} In the proofs of Lemma~\ref{lem:linecount} and Proposition~\ref{prop:M1eprime}, the assumption $p>3$ is used only for the isomorphism types. The arguments with fixed lines hold for all odd $p$. For $p=3$ they say that the regular subgroups that fix $Z$ are
the members of family (I) with $b=0$ and, for the members with $b\neq0$ and $t=0$, their conjugates under $K$. Each of the second kind fixes exactly one of the $p+1=4$ lines of $V/Z$. Conjugation by elements of $K$ gives bijections between the sets that belong to the four lines, and preserves the types. So the number for the members with $b\neq0$ has to be multiplied by four. There are $(p+1)(p-1)p^3=216$ subgroups that do not fix $Z$.

Let $c=s$ and $bc=0$. If $b=0$, there are $27$ choices for $(a,c,t)$. If $b\neq0$, then $c=s=0$, and there are $2\cdot3$ choices for $(b,a)$. So
\[
e'(C_3^3,M_1)=27+4\cdot6=51 .
\]
Let $c\neq s$ and $bc=0$. If $b=0$, there are $27\cdot2$ choices for $(a,c,t,s)$. If $b\neq0$, then $c=0$ and $s\neq0$, and there are $2\cdot3\cdot2$
choices for $(b,a,s)$. So
\[
e'(M_1,M_1)=54+4\cdot12+216=318 .
\]
Finally $|\Aut(C_3^3)|=26\,|\Aut(M_1)|$, and $26\cdot51=1326$. Theorem~\ref{thm:byott} gives the values of $e$.
\end{proof}

The members of family (I) with $bc\neq0$ have exponent $9$. In the same way they give $e'(C_9\times C_3,M_1)=48$ and $e'(M_2,M_1)=96$, in agreement with the
enumeration. These two values and the other values for $p\le3$ are not formalised.

\section{The formal proof}\label{sec:lean}

The formalisation uses Lean~4 \cite{Lean4} and Mathlib \cite{Mathlib}.
The files are public at \url{https://github.com/zenouz-ai/skew-braces-p3}. This paper describes version 1.2.0. All versions are archived at \url{https://doi.org/10.5281/zenodo.25665168}.
The versions are Lean 4.38.0-rc2 and the matching release of Mathlib.
We state what it proves, and how the formal statements relate to the ones in this paper. These are the main formal theorems.
\begin{center}\small
\begin{tabular}{ll}
\toprule
In this paper & In Lean\\
\midrule
Theorem \ref{thm:main} & \nolinkurl{main_table}\\
Theorem \ref{thm:duality}, the bijection & \nolinkurl{exists_braceIsoClasses_equiv}, \nolinkurl{TwistForm.IsDual.dual_dual}\\
Theorem \ref{thm:duality}, the formulas \eqref{eq:sym} & \nolinkurl{eTilde_symm}, \nolinkurl{hgsCount_symm}\\
Theorem \ref{thm:dictionary} & \nolinkurl{braceOfRegular_toSubgroup}, \nolinkurl{toSubgroup_braceOfRegular},\\
 & \nolinkurl{autConj_iff_nonempty_braceIso}, \nolinkurl{circMulEquiv}\\
Theorem \ref{thm:family} & \nolinkurl{cp2xCpSubgroup_bijective}\\
Theorem \ref{thm:families} & \nolinkurl{exists_fam_of_isRegular}, \nolinkurl{famOne_isRegular}, \nolinkurl{famTwo_isRegular},\\
 & \nolinkurl{famOne_injective}, \nolinkurl{famTwo_injective}, \nolinkurl{famOne_ne_famTwo}\\
Proposition \ref{prop:orders}, $(B,+)$ abelian & \nolinkurl{orderOf_circElem}\\
Proposition \ref{prop:form} & \nolinkurl{existsUnique_isDual}\\
Proposition \ref{prop:fibre} & \nolinkurl{ePrime_M1_CpCubed_eq_card_altForms},\\
 & \nolinkurl{ePrime_M2_Cp2xCp_eq_card_altForms}\\
Lemma \ref{lem:Zann}, $Z=\Ann(B)$ & \nolinkurl{annihilator_eq_center}\\
Lemma \ref{lem:biskew} & \nolinkurl{isBiSkew_iff}\\
Remark \ref{rem:biskew} & \nolinkurl{isBiSkew_cp2xCp_iff}, \nolinkurl{isBiSkew_famOne_iff}\\
Proposition \ref{prop:dual} & \nolinkurl{exists_braceIso_swap_dual}\\
Proposition \ref{prop:fail} & \nolinkurl{eTilde_CpFourth_M1xCp_lt}, \nolinkurl{card_mulAut_mul_hgsCount_lt}\\
Proposition \ref{prop:cyclic} & \nolinkurl{symmetry_of_cyclic_index_p}\\
Proposition \ref{prop:three} & \nolinkurl{hgs_M1_M1_three}, \nolinkurl{hgs_CpCubed_M1_three}\\
\bottomrule
\end{tabular}
\end{center}

\subsection*{Definitions} The five groups are given explicitly, as products or semidirect products of the groups $\Z/n$. Regular subgroups are
defined by simple transitivity. The number $\et(G,N)$ is defined as the number of $\Aut(N)$-orbits of regular subgroups of
$\Hol(N)$ isomorphic to $G$, and it is proved to be the number of isomorphism classes of skew braces (Theorem~\ref{thm:dictionary}).

\subsection*{Hopf--Galois structures} In Lean, $e(G,N)$ is \emph{defined} by the formula in Theorem~\ref{thm:byott}. It is proved that this
number counts the $\Aut(N)$-orbits of regular embeddings $G\to\Hol(N)$, so it is an integer. \lean{hgsCount_eq_card_regEmb_orbits}
The theorems of Greither--Pareigis and Byott, which relate these embeddings to Hopf algebras acting on field extensions, are not formalised.

\subsection*{What is trusted} No theorem in the formalisation uses an unproved assumption: Lean reports only its standard
axioms \texttt{propext}, \texttt{Classical.choice} and \texttt{Quot.sound}.

\subsection*{Differences from the text} The formal proofs follow the arguments given here, with these exceptions.
\begin{itemize}
\item Theorem~\ref{thm:main} is proved one additive group at a time, and then stated once for all $G$ and $N$ of order $p^3$. That the five groups are
pairwise non-isomorphic is deduced from the orders of their automorphism groups.
\item In Theorem~\ref{thm:duality}, the bijection and the properties of $\widehat B$ are proved in Lean as in Section~\ref{sec:duality}. The text uses Proposition~\ref{prop:orders} to see that the two groups have the same exponent. The formal proof takes this from the zero entries in
Theorem~\ref{thm:main}. The Lean theorems for \eqref{eq:sym} are deduced from the values in Theorem~\ref{thm:main}, as a check. A general theorem, that both formulas follow when all skew braces concerned have duals, is proved separately (\nolinkurl{hgsCount_eq_of_hasDuals}), and it is used for Propositions~\ref{prop:fibre} and~\ref{prop:cyclic}.
\item In Proposition~\ref{prop:form} the formal proof does not use that the forms are a group of order $p$. For the existence it takes a class in $B/Z$ that is fixed by all $\lambda_a$, and chooses the form so that this class commutes with a second generator. For the uniqueness it uses the argument of the uniqueness statement in the proof of Proposition~\ref{prop:fail}. The formal statement is about alternating maps $B\times B\to\Ann(B)$ that vanish on their own values and are invariant under all $\lambda_a$. That $\omega\neq0$ is not stated separately.
\item In Lemma~\ref{lem:Zann} the formal statement is $Z=\Ann(B)$. It is deduced from Proposition~\ref{prop:form}, whose formal proof finds a central subgroup in the annihilator directly. That $B/Z$ is elementary abelian is not stated.
\item In Proposition~\ref{prop:biskewcount} the numbers of bi-skew ones are not formalised. The criterion behind them, Remark~\ref{rem:biskew}, is formalised for the additive groups $\Cpp$ and $C_p^3$.
\item The other remarks are not formalised: the duality with generators and the finer symmetry for each $m$ in Section~\ref{sec:duality}, and the examples in the introduction and in Section~\ref{sec:small}. Of the values for $p\le3$, exactly the two values of $e'$ and the two values of $e$ in Proposition~\ref{prop:three} are formalised.
\item Proposition~\ref{prop:orders} is formalised if $(B,+)$ is abelian, and not in general. This case is what the formal proof of Proposition~\ref{prop:fail} uses. There the uniqueness statement is proved with a fixed point of the $p$-group $(B,\circ)$ on $B/R$, where $R$ is the radical of the form. The skew brace that is missed is given by an explicit formula for $\lambda$, and not by generators. The numbers for $p=5$ after the proof are not formalised.
\item In Proposition~\ref{prop:fibre} the text gives a bijection and counts $\Omega$ directly. The formal proof shows $|\Omega|\,|\Aut P|=|\Aut A|$ by counting isomorphisms, and then uses the duality and the orders of the automorphism groups.
\item In Example~\ref{ex:notbiskew} the formulas are formalised, but not that $Z$ is the set of all $(z;0,0)$ and that $k$ is additive for $\circ$. That $B$ is not bi-skew is proved with Lemma~\ref{lem:biskew}.
\item Proposition~\ref{prop:cyclic} is stated in Lean for every semidirect product $C_{p^{n-1}}\rtimes C_p$ that is not abelian. The uniqueness of $P$, which the text takes from \cite{Hup67}, is proved there. Proposition~\ref{prop:orders} is needed only if $(B,+)$ is abelian.
\item Example~\ref{ex:p2} and Sections~\ref{sec:pairs}, \ref{sec:coh} and~\ref{sec:geometry} are not formalised.
\item In the proof of Theorem~\ref{thm:family}, the formal proof does not form the quotient \eqref{eq:quot}. It works with elements of $H$
whose left parts agree modulo $Z$.
\item The Lean theorems behind Theorem~\ref{thm:orbits} state the numbers of orbits. The representatives in
Table~\ref{tab:orbits} are the normal forms used in their proofs. The same holds for Theorem~\ref{thm:elemorbits} and Table~\ref{tab:elemorbits}.
\item Lemma~\ref{lem:transport} is proved in Lean in a more general form, for two groups with a bijection between them. The groups $M_1$ and $M_2$ are given there by their usual coordinates, and not by \eqref{eq:star}. The counting argument in Propositions~\ref{prop:M2orbits} and~\ref{prop:M1one} is proved for an arbitrary finite set with two equivalence relations. There $\tau_d$ is defined by \eqref{eq:twist}, and it is checked with the formulas for the parameters that it commutes with $K$.
\item In Lemma~\ref{lem:linecount} the text uses the action of $H$ on $V/Z$ and its fixed lines. The formal proof writes every subgroup that fixes $Z$ as
one of $p+1$ explicit conjugates of a member of family (I). In Proposition~\ref{prop:elemeprime}, the formal proof also counts the
subgroups with $|T|=p^2$ by pairs $(H,L)$, and does not use \eqref{eq:plane}.
\item In Proposition~\ref{prop:M1eprime}, the formal proof writes every subgroup that does not fix $Z$ as one of $p+1$ explicit conjugates of a
member of family (II).
\end{itemize}

\subsection*{Status of this paper}\label{sec:status}
This paper is a preprint and has not been peer reviewed. The reader can rely on the following.
\begin{enumerate}
\item \emph{Proved in Lean:} Theorems \ref{thm:main} and \ref{thm:duality}, and every statement that has a green label with the name of a Lean theorem, except for what an orange label says, and with the differences described above. For these, what remains to be judged is whether the formal statement says what is meant.
\item \emph{Proved on paper only:} Proposition~\ref{prop:orders} if $(B,+)$ is not abelian, the second half of Lemma~\ref{lem:Zann}, Example~\ref{ex:p2}, the numbers of bi-skew skew braces in Proposition~\ref{prop:biskewcount}, Sections~\ref{sec:pairs}, \ref{sec:coh} and~\ref{sec:geometry}, the representatives in Tables~\ref{tab:orbits} and~\ref{tab:elemorbits} and the invariants in Proposition~\ref{prop:M1two} (Lean proves the numbers of orbits), the two values $48$ and $96$ after Proposition~\ref{prop:three}, and the remarks and examples listed above. These arguments need the most care from a reader. Theorems \ref{thm:main} and \ref{thm:duality} do not depend on them in Lean.
\item \emph{Computed only:} the numbers for $p=5$ at order $p^4$ (the longer proof that we mention there is not published, so it should not be relied on), and the values for $p\le3$ that are not in Section~\ref{sec:small}. The latter are also in \cite{NZ18}.
\item \emph{Announced only:} the example of order $p^5$ after Proposition~\ref{prop:cyclic}. Its proof is not published yet, so it should not be relied on.
\item \emph{Quoted from the literature:} Theorem~\ref{thm:byott}, which relates regular subgroups to field extensions, and the standard theorems that the paper proofs name, such as those of Hall, Lazard and Engel, and the table of Schur multipliers in Section~\ref{sec:coh}.
\end{enumerate}
The Lean files are public, so every formal proof can be run and studied step by step, also with the help of an AI system. Corrections, questions and simpler proofs are welcome at the address above.

\section*{How these results were found, and the use of AI}
This paper is an independent continuation of the author's doctoral research; the introduction tells its story. The AI systems were Claude, Codex, Gemini and Grok. They wrote the formal proofs and drafts of parts of the text, and reviewed each other's work. The author chose the questions, approved the main statements before they were proved, and directed the work.

The attempt led to more than a check. A formal proof makes every case expensive, so there was a reason to look for fewer cases. This gave the single family in Theorem~\ref{thm:family}, and then the change of addition that
derives the columns for $M_2$ and $M_1$ from the other two. The author asked whether the same change explains the symmetry of the tables. The AI systems first found a long proof, and then a shorter one with Lie rings. The author asked
for a proof by group theory alone, and this led to the argument in Section~\ref{sec:duality}. The author also suggested that the symmetry exchanges a group with its abelian version, and asked for a geometric interpretation. This led to Section~\ref{sec:pairs}, Proposition~\ref{prop:fibre} and Section~\ref{sec:geometry}.

Lean guarantees the formal proofs of the statements listed in Section~\ref{sec:lean}. The author takes full responsibility for the content of the paper. This research received no funding.

\providecommand{\bysame}{\leavevmode\hbox to3em{\hrulefill}\thinspace}
\providecommand{\MR}{\relax\ifhmode\unskip\space\fi MR }
\providecommand{\MRhref}[2]{%
  \href{http://www.ams.org/mathscinet-getitem?mr=#1}{#2}
}
\providecommand{\href}[2]{#2}

\end{document}